\documentclass[11pt,a4paper]{article}
\usepackage[T1]{fontenc}
\usepackage{lmodern}

\usepackage{amsmath,amssymb,amsthm,mathtools}
\numberwithin{equation}{section}
\usepackage{geometry}
\usepackage{needspace}
\usepackage{microtype}

\usepackage[numbers,sort&compress]{natbib}
\usepackage[hidelinks]{hyperref}

\newtheorem{theorem}{Theorem}[section]
\newtheorem{proposition}[theorem]{Proposition}
\newtheorem{lemma}[theorem]{Lemma}
\newtheorem{corollary}{Corollary}[section]
\theoremstyle{remark}
\newtheorem{remark}[theorem]{Remark}

\newcommand{\supp}{\operatorname{supp}}
\newcommand{\lcm}{\operatorname{lcm}}

\newcommand{\norm}[1]{\lVert#1\rVert}
\allowdisplaybreaks[1]
\newcommand{\doi}[1]{[\href{https://doi.org/#1}{\nolinkurl{#1}}]}
\title{Almost additive complements and cancellation between divisor sums of adjacent dimensions}
\author{Yuchen Ding\thanks{\raggedright School of Mathematics, Yangzhou University,
Yangzhou 225002, China, and HUN-REN Alfr\'ed R\'enyi Institute of Mathematics,
Budapest, Pf.~127, H-1364 Hungary. E-mail\ \mbox{[ycding@yzu.edu.cn]}.}
\and Huixi Li\thanks{\raggedright School of Mathematical Sciences and LPMC, Nankai University,
Tianjin 300071, China. E-mail\ \mbox{[lihuixi@nankai.edu.cn]}.}
\and Zihan Zhang\thanks{\raggedright Corresponding author. School of Mathematical Sciences and LPMC, Nankai University,
Tianjin 300071, China. E-mail\ \mbox{[2211056@mail.nankai.edu.cn]}.}}
\date{}
\hypersetup{pdftitle={Almost additive complements and cancellation between divisor sums of adjacent dimensions},
pdfauthor={Yuchen Ding, Huixi Li, Zihan Zhang}}
\begin{document}
\maketitle

\begin{abstract}
We prove Ruzsa's conjecture that every almost additive complement
$\mathcal{B}$ of the primes satisfies $|\mathcal{B}\cap[0,X]|/\log X\to\infty$.
This follows from a more general result on prime values of linear forms.
We adapt the method to obtain an analogous result for sums of two squares
and apply it to large gaps on both sides of a prime.
\end{abstract}
\noindent\textbf{2020 Mathematics Subject Classification.} Primary 11N36. Secondary 11N05, 11P32, 11B13, 11E25.\par
\noindent\textbf{Keywords.} Additive complements, prime gaps, sums of two squares, sieve weights.

\section{Introduction}

Goldbach's conjecture asserts that every even integer greater than two is
a sum of two primes. It is known that almost all positive even
integers are sums of two primes. This suggests a related question.
Let $\mathcal{P}$ denote the set of primes. How sparse can a set $\mathcal{B}$ of nonnegative
integers be if $\mathcal{P}+\mathcal{B}$ is to contain every sufficiently
large integer, or almost all positive integers?
Write $B(X)=|\mathcal{B}\cap[0,X]|$ for a set
$\mathcal{B}$ of nonnegative integers. We use the same convention for other sets.
We call $\mathcal{B}$ an \emph{almost additive complement}
of a set $\mathcal{A}$ if $\mathcal{A}+\mathcal{B}=\{a+b\mid a\in \mathcal{A},\ b\in \mathcal{B}\}$ has asymptotic density one.
Ruzsa~\cite[Conjecture~1, p.~270]{Ruzsa1998} asked in 1998 whether every
almost additive complement of the primes satisfies $B(X)/\log X\to\infty$.
Let $\pi(X)$ be the number of primes up to $X$. The prime number theorem and the bound
\begin{equation*}
|(\mathcal{P}+\mathcal{B})\cap[1,X]|\le\pi(X)B(X)
\end{equation*}
give only
\begin{equation*}
\liminf_{X\to\infty} B(X)/\log X\ge1.
\end{equation*}

The problem originated with the stronger requirement that $\mathcal{P}+\mathcal{B}$ contain every
sufficiently large integer. In 1954, Lorentz~\cite{Lorentz1954} constructed
complements for general infinite sets, and Erd\H{o}s~\cite[Theorem~1]{Erdos1954}
gave such a complement of the primes with $B(X)\ll(\log X)^2$. For coverage in
density one, Wolke~\cite{Wolke1996} proved in 1996 that for every positive
function $h(X)\to\infty$ there is a set $\mathcal{B}$ with
$B(X)\ll h(X)\log X\log\log X$ such that only $o(X)$ integers up to $X$
lie outside $\mathcal{P}+\mathcal{B}$.
As Ruzsa~\cite[p.~269]{Ruzsa1998} observed, Wolke obtains this bound
using only primes and their immediate neighbours as shifts. More precisely,
for each $b\in \mathcal{B}$ there is a prime $q$ such that $b\in\{q-1,q,q+1\}$.
In the same year
Kolountzakis~\cite[Theorem~1]{Kolountzakis1996} obtained
$B(X)\ll\log X\log\log X$ without this restriction on $\mathcal{B}$.
In 1998, Ruzsa~\cite[Theorem~1]{Ruzsa1998} proved that,
for each prescribed function $\omega(X)\to\infty$, there exists an almost
complement $\mathcal{B}_\omega$ with $B_\omega(X)\ll\omega(X)\log X$. He also constructed,
for every $\varepsilon>0$, a set $\mathcal{B}$ with $B(X)\ll_\varepsilon\log X$ for which
$\mathcal{P}+\mathcal{B}$ has lower density greater than $1-\varepsilon$.

Thus the divergence in Ruzsa's conjecture can be arbitrarily slow.
Under the stronger assumption that $\mathcal{P}+\mathcal{B}$ contains all sufficiently
large integers, Radomskii~\cite[Theorems~1.1 and~1.2]{Radomskii2026}
proved in 2026 that $B(X)\gg\log X\log\log X$. This establishes a quantitative form of Ruzsa's
Conjecture~2 \cite{Ruzsa1998} and settles the
$O(\log x)$ question in Erd\H{o}s Problem~32
\cite{ErdosProblem32}.

Dai and Pan~\cite[Theorem~1.2]{DaiPan2014} proved in 2014 that for
every $\omega(X)\to\infty$ there is a set $\mathcal{B}\subseteq\mathcal{P}$ with
$B(X)\ll\omega(X)\log X$ such that $\mathcal{P}+\mathcal{B}$ contains almost all even
integers.

To test whether $n$ belongs to $\mathcal{P}+\mathcal{B}$, we ask whether one of the forms
$n-b$, $b\in \mathcal{B}$, is prime. We first consider the same question for
primitive linear forms $an+b$, where $a>0$ and $\gcd(a,b)=1$.
Maynard~\cite{Maynard2016} studied clusters of primes among the values
of such forms in 2016. Here we ask how often none of the values is prime. Results on long strings of composite values have been obtained by
Ford, Konyagin, Maynard, Pomerance and Tao~\cite{FKMPT}, who studied
gaps in general sieved sets. In particular, they showed that, for a
fixed nonconstant polynomial with positive leading coefficient, there
are long intervals of consecutive integers at which the polynomial
takes only composite values. Our first theorem applies uniformly to
families of up to $C\log X$ linear forms whose constant terms may
have either sign and vary with $X$.

For a fixed family $\ell_i(n)=a_i n+b_i$, choose distinct primes $q_i$ with
$q_i\nmid a_i$. The Chinese remainder theorem gives a residue class modulo
$\prod_i q_i$ on which $q_i\mid\ell_i(n)$ for every $i$. All the values are
therefore composite for sufficiently large $n$ in this class. The modulus
depends on the family.
When the family varies with $X$, we seek a positive
proportion depending only on the slope bound $A$ and the constant $C$ in
$m\le C\log X$.

\Needspace{7\baselineskip}
\begin{theorem}\label{thm:affine}
Fix $C>0$ and a positive integer $A$. There are constants $\delta>0$
and $X_1$, depending only on $C$ and $A$, with the following property. For every real
$X\ge X_1$ and every family of $m\le C\log X$ distinct primitive
forms $\ell_i(n)=a_i n+b_i$ with $1\le a_i\le A$ and $|b_i|\le X$,
\begin{equation}\label{eq:main-affine}
 \#\{n\in\mathbb{Z}\mid X/2<n\le X,\ \ell_i(n)\notin\mathcal{P}\text{ for every }i\}
 \ge\delta X.
\end{equation}
In particular, if $0\le b_i\le X$ for every $i$, then all $m$ values
are composite for $\gg_{C,A}X$ integers $n\in(X,2X]$.
\end{theorem}

For $m=o(\log X)$ the elementary bound $m \pi\big((A+1)X\big)$ for the number
of exceptions is already $o(X)$. Theorem~\ref{thm:affine} reaches every
fixed multiple of $\log X$ and allows families for which a prime divides
$\prod_i\ell_i(n)$ for every integer $n$.

Taking $\ell_b(n)=n-b$ for $b\in \mathcal{B}$ gives the following corollary.
Its last assertion proves Conjecture~1 of Ruzsa~\cite[p.~270]{Ruzsa1998}, from which his Conjectures~2 and~3 follow immediately. 

\begin{corollary}\label{cor:omission}
For every fixed $C>0$ there are constants $\delta>0$ and $X_0$, depending only on $C$, such that every real $X\ge X_0$ and every set $\mathcal{B}\subseteq[0,X]\cap\mathbb{Z}$ with $|\mathcal{B}|\le C\log X$ satisfy
\begin{equation*}
 \#\{n\in\mathbb{Z}\mid X/2<n\le X,\ n\notin\mathcal{P}+\mathcal{B}\}\ge\delta X.
\end{equation*}
The constants are independent of $\mathcal{B}$. Consequently, if $\mathcal{B}\subseteq\mathbb{Z}_{\ge0}$ and $\mathcal{P}+\mathcal{B}$ has asymptotic density one, then $B(X)/\log X\to\infty$.
\end{corollary}

\begin{remark}
Aquila~\cite[Theorem 1 ]{Aquila2026} independently proved Ruzsa’s density-one conjecture for
additive complements of the primes.
\end{remark}

\begin{proof}
Apply Theorem~\ref{thm:affine} with $A=1$ to the distinct primitive
forms $n-b$, $b\in \mathcal{B}$. Their constant terms lie in $[-X,0]$, and
none of their values is prime precisely when $n\notin\mathcal{P}+\mathcal{B}$.
This gives the first assertion with the same $\delta$ as in the theorem for $A=1$.

If $B(X)\le C\log X$ for arbitrarily large $X$, apply the first assertion
to $\mathcal{B}\cap[0,X]$. Any representation $n=p+b$ with $n\le X$,
$p\in\mathcal{P}$ and $b\in\mathcal{B}$ has $b\le X$. Thus $\mathcal{P}+\mathcal{B}$
misses at least $\delta X$ integers up to each such $X$, contrary
to density one.
\end{proof}
The factor $\omega(X)$ in the result of Dai and Pan cannot be replaced by a constant.
Indeed, $\mathcal{B}'=\mathcal{B}\cup(\mathcal{B}+1)$ is then an almost complement of the primes
and $B'(X)\le2B(X)$, so Corollary~\ref{cor:omission} gives
$B(X)/\log X\to\infty$.

Our second covering result concerns the positive integers
$\mathcal{S}_2=\{u^2+v^2>0\mid u,v\in\mathbb{Z}\}$. We count each integer once.
Landau~\cite{Landau1908} proved in 1908 that
\begin{equation*}
 S_2(X)\sim K\frac{X}{\sqrt{\log X}},
\end{equation*}
where
\begin{equation*}
 K=\frac1{\sqrt2}\prod_{p\equiv3\,(\mathrm{mod}\,4)}(1-p^{-2})^{-1/2}.
\end{equation*}
Thus counting pairs in $\mathcal{S}_2+\mathcal{B}$ gives only the lower
bound
\begin{equation*}
\liminf_{X \to \infty} \frac{B(X)}{\sqrt{\log X}} \ge \frac{1}{K}
\end{equation*}
when the sumset has
density one.

\begin{theorem}\label{thm:squares}
For every fixed $C>0$, there are constants $\delta_2>0$ and $X_3$,
depending only on $C$, such that, for every real $X\ge X_3$ and every set
$\mathcal{B}\subseteq[0,X]\cap\mathbb{Z}$ with $|\mathcal{B}|\le C\sqrt{\log X}$,
\begin{equation}\label{eq:main-squares}
 \#\{n\in\mathbb{Z}\mid X/2<n\le X,\ n\notin\mathcal{S}_2+\mathcal{B}\}
                   \ge\delta_2 X.
\end{equation}
Both constants are independent of $\mathcal{B}$.
Consequently, if $\mathcal{B}\subseteq\mathbb{Z}_{\ge0}$ and
$\mathcal{S}_2+\mathcal{B}$ has asymptotic density one, then
\begin{equation*}
\lim_{X \to \infty} \frac{B(X)}{\sqrt{\log X}} = \infty.
\end{equation*}
\end{theorem}

For a positive integer $H$ and $\mathcal{B}=\{0,\ldots,H-1\}$, an integer
$n$ lies in $\mathcal{S}_2+\mathcal{B}$ precisely when $(n-H,n]$ meets
$\mathcal{S}_2$.
Let $H=h\sqrt{\log X}$, where $h=h(X)\to\infty$ arbitrarily slowly.
In 1994, Hooley~\cite{Hooley1994} proved that there are constants
$c_1,c_2>0$ such that
\begin{equation*}
 c_1h\le \#\bigl(\mathcal S_2\cap(x,x+H]\bigr)\le c_2h
\end{equation*}
for all but $o(X)$ integers $x\in[X,2X]$.
For every fixed $C>0$, take $H=\lfloor C\sqrt{\log X}\rfloor$
and consecutive translates in Theorem~\ref{thm:squares}. This gives
a positive proportion of integer endpoints $n\in(X/2,X]$ for which
$(n-H,n]$ contains no sum of two squares. This statement counts
integer endpoints rather than consecutive gaps with equal weight.
It does not by itself give a positive proportion of large gaps
when each gap is counted once. The study of individual gaps between
sums of two squares goes back to Bambah and
Chowla~\cite{BambahChowla1947} in 1947. Let
$s_1<s_2<\cdots$ be the positive integers in $\mathcal S_2$.
In 1947, they proved that
\begin{equation*}
 s_{n+1}-s_n\ll s_n^{1/4}.
\end{equation*}
In the other direction, Erd\H{o}s~\cite{Erdos1951} proved in 1951 that
\begin{equation*}
 s_{n+1}-s_n\gg
 \frac{\log s_n}{\sqrt{\log\log s_n}}
\end{equation*}
for infinitely many $n$. In 1982, Richards~\cite{Richards1982}
showed that
\begin{equation*}
 \limsup_{n\to\infty}
 \frac{s_{n+1}-s_n}{\log s_n}\ge\frac14.
\end{equation*}
Dietmann, Elsholtz, Kalmynin, Konyagin and
Maynard~\cite{DEKKM2023} improved the constant $1/4$
to $390/449$ in 2023.

We next consider gaps on both sides of a prime. Let $p_n$ denote the $n$th
prime. Maier~\cite{Maier1981} in 1981 and Ford, Maynard and
Tao~\cite{FordMaynardTao2018} in 2018 gave lower bounds for the largest
minimum gap in a chain of consecutive prime gaps.
A natural problem is how
many primes have this property.
In 1987 Cheer and Goldston~\cite{CheerGoldston1987} showed that,
for some fixed $\lambda>1$ and all sufficiently large $X$, the interval
$(m,m+\lambda\log X]$ contains no prime for a positive proportion of
the integers $X<m\le 2X$. In 2010 Bazzanella, Languasco and
Zaccagnini~\cite[Theorem~3]{BLZ2010} showed that one can take
$\lambda=1.145$ when the integer starting points range over $1\le m\le X$.

In 2026, OpenAI~\cite[Theorem~1.1]{OpenAI2026}
obtained a positive lower proportion of indices with $p_{n+1}-p_n>C\log p_n$
for every fixed $C>0$. We show that a positive proportion of primes $p_n$ have gaps exceeding
$C\log p_n$ on both sides.

\Needspace{6\baselineskip}
\begin{theorem}\label{thm:isolation}
For every fixed $C>0$ there are constants $c>0$ and $X_2$, depending only on $C$, such that, for every real $X\ge X_2$,
\begin{equation}\label{eq:main-isolation}
 \#\left\{p_n\in(X,2X]\ \middle|\
 \begin{aligned}
 p_n-p_{n-1}&>C\log p_n,\\
 p_{n+1}-p_n&>C\log p_n
 \end{aligned}\right\}
 \ge c\frac X{\log X}.
\end{equation}
\end{theorem}

Erd\H{o}s and Prachar~\cite[p.~256]{ErdosPrachar1962} asked in 1962 whether
\begin{equation*}
\frac{p_n}{n}<\frac{p_{n+1}}{n+1}
\end{equation*}
holds on a set of indices of positive lower density.
OpenAI~\cite[Corollary~1.2]{OpenAI2026} deduced a positive answer from the one-sided gap result. From Theorem~\ref{thm:isolation} we obtain the following stronger result.

\begin{corollary}\label{cor:ratios}
The set of indices $n\ge2$ satisfying
\begin{equation*}
 \frac{p_{n-1}}{n-1}<\frac{p_n}{n}<\frac{p_{n+1}}{n+1}
\end{equation*}
has positive lower asymptotic density.
\end{corollary}

\begin{proof}
Take $C=2$ in Theorem~\ref{thm:isolation}. For every sufficiently
large $N$, apply that theorem with $X=p_N/2$. All counted primes
have index at most $N$, and the prime number theorem gives
\begin{equation*}
 \frac{p_N/2}{\log(p_N/2)}\sim\frac N2.
\end{equation*}
Thus a fixed positive proportion of the indices up to $N$
satisfy both gap inequalities.

For all sufficiently large such indices, the prime number theorem
also gives $p_n/n<2\log p_n$ and $p_{n-1}/(n-1)<2\log p_n$.
The two gap inequalities therefore imply
\begin{equation*}
 p_n-p_{n-1}>\frac{p_{n-1}}{n-1}
 \quad \text{and} \quad
 p_{n+1}-p_n>\frac{p_n}{n}.
\end{equation*}
Rearranging gives the required inequalities. Removing finitely
many indices does not affect positive lower asymptotic density.
\end{proof}

Our argument uses ideas from the work of
Goldston and Y{\i}ld{\i}r{\i}m~\cite{GoldstonYildirim2005},
Maynard~\cite{Maynard2015}, Iwaniec~\cite{Iwaniec1976},
McGrath~\cite{McGrath2022}, and OpenAI~\cite{OpenAI2026}.

Let $\mathcal A_X$ be a finite index set, and let
$u_a(n)$, $a\in\mathcal A_X$, take integer values.
We form $Z(n)$ by combining multidimensional M\"obius divisor
sums indexed by subsets $\mathcal U\subseteq\mathcal A_X$
of different sizes, and use $Z(n)^2$ as a nonnegative weight.
We choose functions $f_j$ of $j$ variables so that $f_j$
nearly cancels the function obtained by integrating the last
variable of $f_{j+1}$.
Thus, we obtain cancellation between the contributions
from dimensions $j$ and $j+1$.
More precisely, we choose the functions $f_j$ so that
\begin{equation*}
 \sum_j\alpha_j\|f_j+T_\beta f_{j+1}\|_{2,\beta}^2
\end{equation*}
is arbitrarily small compared with
\begin{equation*}
 \sum_j\alpha_j\|f_j\|_{2,\beta}^2,
\end{equation*}
where $\alpha_j=\lambda^j/j!$ and $\lambda>0$ is fixed.
Here $T_\beta$ integrates the last variable with weight
$u^{\beta-1}/\Gamma(\beta)$, and the norms use the same weight
in each variable.
We take $\beta=1$ for the prime problems and
$\beta=1/2$ for sums of two squares.

For the prime problems, define $Z_a(n)$, $a\in\mathcal A_X$,
by restricting the divisor associated with $a$ to $1$ in every
divisor sum in $Z(n)$ whose index set contains $a$.
Let $D_G^Q(n,a)$ be the one-variable divisor sum defined
in Section~\ref{sec:mechanism}, with $G(0)=1$. Put
\begin{equation*}
 U(n)=\sum_{a\in\mathcal A_X}
       D_G^Q(n,a)^2Z_a(n)^2.
\end{equation*}
If $u_a(n)$ is a prime greater than $X^\tau$, the support
conditions force the corresponding divisor to be $1$.
Hence $Z(n)=Z_a(n)$ and $D_G^Q(n,a)=G(0)=1$, which gives
\begin{equation*}
 Z(n)^2
 \mathbf1_{\{\exists a:\,u_a(n)\in\mathcal P,\ u_a(n)>X^\tau\}}
 \le U(n).
\end{equation*}

For sums of two squares, we use divisor sums based on the
conditions $p\parallel n-b$ for primes $p\equiv3\,(\mathrm{mod}\,4)$.
Such a prime cannot divide a sum of two squares exactly once.
Thus, when $n-b\in\mathcal S_2$, only the divisor $1$
contributes in the corresponding coordinate.
The same construction gives $Z(n)^2\le U(n)$ whenever
$n-b\in\mathcal S_2$ for at least one prescribed shift $b$.

In each setting, let $\mathbb E_X H=\sum_{n\in\mathcal N_X}\omega_X(n)H(n)$,
where $\mathcal N_X$ is the set of integers under consideration and
$\omega_X(n)\ge0$ is the weight for that average. The correlation estimates give
\begin{equation*}
 \mathbb E_X Z^2=w+o(1),\qquad
 \mathbb E_X Z^4=O(1),\qquad
 \mathbb E_X U=c_Gv+o(1),
\end{equation*}
where $w>0$, and the functions are chosen so that $c_Gv$
is sufficiently small compared with $w$.
The integers for which some expression takes a prime value
at most $X^\tau$ form an exceptional set whose
$\mathbb E_X$-average is $o(1)$.
By Cauchy--Schwarz and the fourth moment bound, this set
also contributes $o(1)$ to the average of $Z^2/w$.
For sums of two squares, the exceptional set is empty.
Since the total normalized weight is $1+o(1)$ and
$\mathbb E_X U/w$ is small, the pointwise bounds leave
a fixed positive amount of weight on the integers we wish
to count. Using Cauchy--Schwarz once more gives a positive
proportion of integers for linear forms and sums of two
squares, and a positive proportion of primes for the gap problem.

In Section~\ref{sec:functions} we construct the functions used
in the divisor sums. Section~\ref{sec:mechanism} develops the
common moment argument and explains how cancellation between
adjacent dimensions leads to positive lower bounds for the
required counts. We establish the correlation estimates for
linear forms with constant terms of size $O(X)$ in
Section~\ref{sec:conditional}, for the prime-gap problem by
averaging over the central prime in
Section~\ref{sec:prime-average}, and for sums of two squares
in Section~\ref{sec:squares-correlations}.
Finally, Section~\ref{sec:applications} applies these estimates
to prove the main theorems.

All logarithms are natural, and
$\mathbf1_{\mathcal E}$ denotes the indicator of $\mathcal E$.
The letter $p$ denotes a prime, $\gamma$ is Euler's constant,
and $\varphi$ is Euler's totient function.
For an integer $m$, we write $p\parallel m$ if
$p\mid m$ and $p^2\nmid m$.
The dimensions and test functions are fixed before
$X$ tends to infinity.

\section{Construction of the cancelling functions}\label{sec:functions}

We construct the cancelling functions and their cumulative integrals,
using Lebesgue measure for primes and a weighted measure for sums of
two squares.

\subsection{Cancellation with unweighted integrals}

Fix $\tau>0$. For $j\ge1$, let
\begin{equation*}
 \mathcal{T}_j=\{(t_1,\ldots,t_j)\in(0,\infty)^j
                    \mid t_1+\cdots+t_j<\tau\}.
\end{equation*}
(We take $\tau=1/16$ in the applications.)
The notation $C_c^\infty(\mathcal{T}_j)$ means smooth functions with
compact support contained in this open set, extended by zero when
necessary.
After extension by zero, the function vanishes whenever
any coordinate is zero.
We write $f_0$ for a real number and $f_j(t_1,\ldots,t_j)$ for a
function of $j$ variables when $j\ge1$.
We call the number of variables of a function its dimension,
and regard $f_0$ as having dimension zero.
A function $f_j$ of $j$ variables is called symmetric if
\begin{equation*}
 f_j(t_{\sigma(1)},\ldots,t_{\sigma(j)})
   =f_j(t_1,\ldots,t_j)
\end{equation*}
for every permutation $\sigma$ of $\{1,\ldots,j\}$ and all
$(t_1,\ldots,t_j)$ in its domain.
Integrating the last variable of $f_{j+1}$ gives a function of the
first $j$ variables. We set
\begin{equation*}
 (Tf_{j+1})(t_1,\ldots,t_j)
    =\int_0^\infty f_{j+1}(t_1,\ldots,t_j,u)\,\mathrm{d} u.
\end{equation*}
For $j=0$, the list of remaining variables is empty and
$Tf_1=\int_0^\infty f_1(u)\,\mathrm{d} u$ is a real number.
For a function $f$ of $j\ge1$ variables, we write
\begin{equation*}
 \norm{f}_2^2
 =\int_{[0,\infty)^j}|f(t_1,\ldots,t_j)|^2\,\mathrm{d} t_1\cdots\,\mathrm{d} t_j.
\end{equation*}
For $j=0$, $f$ is a real number, and we set $\norm{f}_2^2=|f|^2$.

We use the following lemma of
OpenAI~\cite[Lemma~4.1]{OpenAI2026}.
A closely related construction was used earlier by
Maynard~\cite[Section~7]{Maynard2015}.
We include its proof for completeness.

\begin{lemma}\label{lemprofile}
For every $\lambda>0$ and $\varepsilon>0$, there is a nonnegative
$g\in C_c^\infty((0,\infty))$ such that
\begin{equation*}
 \int_0^\infty g(u)^2\,\mathrm{d} u=1,\qquad
 \int_0^\infty g(u)\,\mathrm{d} u=\sqrt\lambda,\qquad
 \int_0^\infty ug(u)^2\,\mathrm{d} u<\varepsilon.
\end{equation*}
\end{lemma}
\begin{proof}
For $R\ge2$, choose a smooth function $\phi_R$ supported in $(1/2,2R)$
such that $0\le\phi_R(u)\le 1/u$ for all $u>0$ and
$\phi_R(u)=1/u$ for $1\le u\le R$.
Then
\begin{equation*}
 \int\phi_R\ge\log R,\qquad
 \frac12\le\int\phi_R^2\le2,\qquad
 \int u\phi_R(u)^2\,\mathrm{d} u\le\log(4R).
\end{equation*}
Put $g_0=\phi_R/\norm{\phi_R}_2$, $c=\lambda/(\int g_0)^2$, and $g(u)=c^{-1/2}g_0(u/c)$. A change of variables gives the first two equalities in the lemma, while when $R$ is sufficiently large we have
\begin{equation*}
 \int ug(u)^2\,\mathrm{d} u
 =\lambda\frac{\int u\phi_R(u)^2\,\mathrm{d} u}{(\int\phi_R)^2}
 \le\lambda\frac{\log(4R)}{(\log R)^2} < \varepsilon,
\end{equation*}
completing the proof of the lemma.
\end{proof}

The following lemma follows from
OpenAI~\cite[Proposition~4.2]{OpenAI2026} by rescaling the variables.
We include a proof for completeness.
\begin{lemma}\label{lemcancellation}
For every $\lambda>0$ and $\eta>0$, there are a positive integer $k$,
a real number $f_0$, and, for each $1\le j\le k$, a real symmetric
function $f_j\in C_c^\infty(\mathcal{T}_j)$ of the variables
$t_1,\ldots,t_j$ with the following property. Put $f_{k+1}=0$ and
$\alpha_j=\lambda^j/j!$. Then
\begin{equation}\label{eqwv}
 w=\sum_{j=0}^k\alpha_j\norm{f_j}_2^2>0,\qquad
 v=\lambda\sum_{j=0}^k\alpha_j\norm{f_j+Tf_{j+1}}_2^2<\eta w.
\end{equation}
\end{lemma}

\begin{proof}
Choose $g$ as in Lemma~\ref{lemprofile} with
$\mu=\int_0^\infty ug(u)^2\,\mathrm{d} u<\tau/4$, and choose $U$ so that
$\supp g\subset(0,U]$. Let $0\le\chi\le1$ be smooth, equal to one
on $[0,\tau/2]$ and zero on $[3\tau/4,\infty)$.
For $k\ge4$ put $h=\lfloor\sqrt k\rfloor$ and $J=k-h$. Set $q_0=1$.
For $1\le j\le k$, write $s_j=t_1+\cdots+t_j$ and put
\begin{equation*}
 q_j(t_1,\ldots,t_j)=k^{j/2}\prod_{i=1}^j g(kt_i).
\end{equation*}
Substitute $u_i=kt_i$ in the integral for $\norm{q_j}_2^2$. This gives
$\norm{q_j}_2^2=(\int_0^\infty g(u)^2\,\mathrm{d} u)^j=1$.
To integrate the last variable of $q_{j+1}$, use
\begin{equation*}
 q_{j+1}(t_1,\ldots,t_j,u)
 =\sqrt{k}\,q_j(t_1,\ldots,t_j)g(ku).
\end{equation*}
Since $\int_0^\infty g(ku)\,\mathrm{d} u=\sqrt{\lambda}/k$, we obtain
\begin{equation}\label{eqproductidentities}
\begin{aligned}
 \norm{q_j}_2&=1 &&(0\le j\le k),\\
 (Tq_{j+1})(t_1,\ldots,t_j)
 &=\sqrt{\frac{\lambda}{k}}\,q_j(t_1,\ldots,t_j) &&(0\le j<k).
\end{aligned}
\end{equation}
Set $f_0=0$ and take $f_j$ to be the zero function of $j$ variables
for $1\le j\le J$ and for $j=k+1$. For $J<j\le k$, define
\begin{equation}\label{eqfamily}
 f_j(t_1,\ldots,t_j)=\frac{(-1)^j}{\sqrt{h\alpha_j}}\,
                    q_j(t_1,\ldots,t_j)\chi(t_1+\cdots+t_j).
\end{equation}
Let $a=\min\supp g>0$. On the support of $f_j$ we have $t_i\ge a/k$
for $1\le i\le j$, and the support of $\chi$ gives $s_j\le3\tau/4$.
Thus $f_j$ has compact support in $\mathcal{T}_j$.
Permuting $t_1,\ldots,t_j$ leaves both $\prod_{i=1}^j g(kt_i)$
and $t_1+\cdots+t_j$ unchanged, so $f_j$ is symmetric.

Under the product density $q_j^2$, the mean of $s_j$ is $j\mu/k\le\mu$.
Since $\chi(s)^2\ge1-2s/\tau$ for $s\ge0$, \eqref{eqfamily} gives
\begin{equation}\label{eqwmass}
 w\ge 1-\frac{2\mu}{\tau}>\frac12.
\end{equation}

For $J<j<k$, put $r_j=\sqrt{(j+1)/k}$. Substituting $x=ku$ in the
last coordinate and using $\int_0^\infty g(u)\,\mathrm{d} u=\sqrt\lambda$, we obtain
\begin{equation}\label{eqinterior}
\begin{aligned}
 &\sqrt{\alpha_j}\left(f_j(t_1,\ldots,t_j)
       +\int_0^\infty f_{j+1}(t_1,\ldots,t_j,u)\,\mathrm{d} u\right)\\
 &\qquad\qquad\qquad\qquad=\frac{(-1)^j q_j(t_1,\ldots,t_j)}{\sqrt{h\lambda}}
     \int_0^\infty g(x)\bigl(\chi(s_j)-r_j\chi(s_j+x/k)\bigr)\,\mathrm{d} x.
\end{aligned}
\end{equation}

Since $\chi$ is uniformly continuous and $x\le U$ on $\supp g$,
we have $\chi(s+x/k)-\chi(s)=o(1)$ uniformly for $s\ge0$ and
$x\in\supp g$. Using $0\le\chi\le1$ and $0\le1-r_j\le h/k$, we obtain
\begin{equation*}
 |\chi(s_j)-r_j\chi(s_j+x/k)|
 \le |\chi(s_j)-\chi(s_j+x/k)|+(1-r_j)
 \le o(1)+h/k=o(1).
\end{equation*}
Thus \eqref{eqinterior} and $\norm{q_j}_2=1$ give
$\alpha_j\norm{f_j+Tf_{j+1}}_2^2=o(1/h)$ uniformly for $J<j<k$.
The $h-1$ such terms contribute $o(1)$ in total.

The terms with $j<J$ vanish, and each endpoint term is at most $1/h$
by \eqref{eqproductidentities}. Hence
\begin{equation*}
 \frac{v}{\lambda}\le\frac{2}{h}+o(1)\to0.
\end{equation*}
Together with $w>1/2$ from \eqref{eqwmass}, this gives $v<\eta w$
for all sufficiently large $k$.
\end{proof}

\subsection{Cumulative functions and removal of a variable}

For the family in Lemma~\ref{lemcancellation}, put $F_0=f_0$ and
$F_{k+1}=0$. For $1\le j\le k$, define
\begin{equation}\label{eqcumulative}
 F_j(v_1,\ldots,v_j)
 =\int_{v_1}^\infty\cdots\int_{v_j}^\infty
     f_j(t_1,\ldots,t_j)\,\mathrm{d} t_j\cdots\,\mathrm{d} t_1.
\end{equation}
Differentiating once with respect to each of $v_1,\ldots,v_j$ gives
\begin{equation}\label{eqmixedderivative}
 (-1)^j\frac{\partial^j F_j}{\partial v_1\cdots\partial v_j}(v_1,\ldots,v_j)
   =f_j(v_1,\ldots,v_j).
\end{equation}
The support of $f_j$ implies that $F_j(v_1,\ldots,v_j)=0$ when all $v_i\ge0$ and $v_1+\cdots+v_j\ge\tau$. Extending $f_j$ by zero, taking the same cumulative integral on $\mathbb{R}^j$, and cutting off the negative coordinate directions gives a smooth compactly supported extension of $F_j$.

Since $f_j$ is supported in $\mathcal{T}_j$, the mixed derivative
$\frac{\partial^j F_j}{\partial v_1\cdots\partial v_j}=(-1)^j f_j$ vanishes whenever
one of the coordinates is zero.
The cumulative function $F_j$ need not vanish there.
In particular, $F_{j+1}(v_1,\ldots,v_j,0)$ can be nonzero, and
\eqref{eqcumulative} gives
\begin{equation}\label{eqfacederivative}
\begin{aligned}
 (-1)^j\frac{\partial^j F_{j+1}}{\partial v_1\cdots\partial v_j}(v_1,\ldots,v_j,0)
 &=\int_0^\infty f_{j+1}(v_1,\ldots,v_j,u)\,\mathrm{d} u\\
 &=(Tf_{j+1})(v_1,\ldots,v_j).
\end{aligned}
\end{equation}
By \eqref{eqmixedderivative} and \eqref{eqfacederivative}, applying
$(-1)^j\frac{\partial^j}{\partial v_1\cdots\partial v_j}$ to
$F_j(v_1,\ldots,v_j)+F_{j+1}(v_1,\ldots,v_j,0)$ gives
$f_j+Tf_{j+1}$. The squared $L^2$ norm of this sum appears in
the definition of $v$.

\subsection{Cancellation with weighted integrals}

For sums of two squares we use weighted integrals.
Let $0<\beta<1$. Recall that
\begin{equation*}
 \Gamma(\beta)=\int_0^\infty e^{-u}u^{\beta-1}\,\mathrm{d}u.
\end{equation*}
In particular, $\Gamma(1/2)=\sqrt\pi$.
For a function $f$ on $[0,\infty)^j$, write
\begin{equation*}
 \norm{f}_{2,\beta}^2
 =\frac{1}{\Gamma(\beta)^j}
  \int_{[0,\infty)^j}|f(t_1,\ldots,t_j)|^2
  \prod_{i=1}^j t_i^{\beta-1}\,\mathrm{d} t_1\cdots\,\mathrm{d} t_j.
\end{equation*}
In dimension zero, we set $\norm{f_0}_{2,\beta}=|f_0|$.
For $j\ge0$, we define $T_\beta$ by
\begin{equation}\label{eq:weighted-deletion}
 (T_\beta f_{j+1})(t_1,\ldots,t_j)
   =\frac{1}{\Gamma(\beta)}
     \int_0^\infty f_{j+1}(t_1,\ldots,t_j,u)
     u^{\beta-1}\,\mathrm{d}u.
\end{equation}
Thus $T_\beta$ integrates the last variable with weight
$u^{\beta-1}/\Gamma(\beta)$.
When $j=0$, the result is a real number.
At $\beta=1/2$, \eqref{eq:weighted-deletion} integrates against
$\mathrm{d} u/\sqrt{\pi u}$. The weight $1/\sqrt{\pi u}$ arises from the arithmetic
calculations in Section~\ref{sec:squares-correlations}.

\begin{lemma}\label{lem:weighted-cancellation}
Fix $0<\beta<1$, $\lambda>0$, $\eta>0$, and $\tau>0$.
There are a positive integer $k$, a real number $f_0$, and, for each
$1\le j\le k$, a real symmetric function
$f_j\in C_c^\infty(\mathcal{T}_j)$ of the variables $t_1,\ldots,t_j$
such that, with $f_{k+1}=0$ and $\alpha_j=\lambda^j/j!$,
\begin{equation*}
 w_\beta=\sum_{j=0}^k\alpha_j\norm{f_j}_{2,\beta}^2=1,
 \qquad
 v_\beta=\lambda\sum_{j=0}^k
       \alpha_j\norm{f_j+T_\beta f_{j+1}}_{2,\beta}^2<\eta.
\end{equation*}
\end{lemma}

\begin{proof}
Take $0\le g_0\in C_c^\infty((0,\infty))$ with
$\norm{g_0}_{2,\beta}=1$.
For $c>0$, set $g(u)=c^{-\beta/2}g_0(u/c)$.
Then $g$ has the same weighted $L^2$ norm as $g_0$,
and its weighted integral is $c^{\beta/2}$ times that of $g_0$.
Thus we may choose $0\le g\in C_c^\infty((0,\infty))$ such that
\begin{equation}\label{eq:weighted-profile}
 \frac{1}{\Gamma(\beta)}\int_0^\infty g(u)^2u^{\beta-1}\,\mathrm{d} u=1,\qquad
 \frac{1}{\Gamma(\beta)}\int_0^\infty g(u)u^{\beta-1}\,\mathrm{d} u=\sqrt\lambda.
\end{equation}
Choose $U>0$ such that $\operatorname{supp}g\subset(0,U]$.

For $k\ge4$, set $q_0=1$ and
\begin{equation*}
 q_j(t_1,\ldots,t_j)
   =k^{j/2}\prod_{i=1}^j g(k^{1/\beta}t_i)
   \qquad(1\le j\le k).
\end{equation*}
The substitution $u=k^{1/\beta}t$ gives
\begin{equation*}
 \frac{t^{\beta-1}}{\Gamma(\beta)}\,\mathrm{d} t
 =\frac1k\frac{u^{\beta-1}}{\Gamma(\beta)}\,\mathrm{d} u.
\end{equation*}
Together with \eqref{eq:weighted-profile}, this gives
\begin{equation}\label{eq:weighted-product}
\begin{aligned}
 \norm{q_j}_{2,\beta}&=1
 &&(0\le j\le k),\\
 T_\beta q_{j+1}&=\sqrt{\frac\lambda k}\,q_j
 &&(0\le j<k).
\end{aligned}
\end{equation}
Put $h=\lfloor\sqrt k\rfloor$ and define
\begin{equation*}
 f_j(t_1,\ldots,t_j)=\frac{(-1)^j}{\sqrt{h\alpha_j}}q_j(t_1,\ldots,t_j)
       \quad(k-h<j\le k),\quad f_j(t_1,\ldots,t_j)=0\quad\text{otherwise}.
\end{equation*}

Since $g$ has compact support in $(0,\infty)$, there exists
$a>0$ such that $\operatorname{supp}g\subset[a,U]$.
On the support of each nonzero $f_j$, we have
$ak^{-1/\beta}\le t_i\le Uk^{-1/\beta}$ for $1\le i\le j$.
Thus every coordinate is bounded away from zero for each fixed $k$.
Moreover, since $j\le k$ and $0<\beta<1$,
\begin{equation*}
 t_1+\cdots+t_j
 \le jUk^{-1/\beta}
 \le Uk^{1-1/\beta}\to0
 \qquad(k\to\infty).
\end{equation*}
Thus, for sufficiently large $k$, each $f_j$ with
$1\le j\le k$ is symmetric and belongs to
$C_c^\infty(\mathcal T_j)$.

Each of the $h$ nonzero terms contributes $1/h$ to $w_\beta$.
For $k-h<j<k$, \eqref{eq:weighted-product} and
$\alpha_j/\alpha_{j+1}=(j+1)/\lambda$ give
\begin{equation*}
 T_\beta f_{j+1}=-\sqrt{\frac{j+1}{k}}\,f_j.
\end{equation*}
Since $0\le1-\sqrt{(j+1)/k}\le h/k$, the interior terms contribute
at most $(h/k)^2$ to $v_\beta/\lambda$. The two endpoint terms
contribute at most $1/h$ each, as in Lemma~\ref{lemcancellation}. Thus
\begin{equation*}
 w_\beta=1,\qquad
 \frac{v_\beta}{\lambda}\le\frac2h+\left(\frac hk\right)^2\to0.
\end{equation*}
Fixing a sufficiently large $k$ proves the lemma.
\end{proof}

\subsection{Weighted cumulative functions}
\label{subsec:fractional-cumulative}

For $0<\beta<1$, $j\ge1$ and
$f\in C_c^\infty(\mathcal T_j)$, put
\begin{equation}\label{eq:fractional-cumulative}
(\mathrm{I}_{\beta,j}f)(v_1,\ldots,v_j)
 =\frac{1}{\Gamma(\beta)^j}
  \int_{[0,\infty)^j} f(v_1+u_1,\ldots,v_j+u_j)
  \prod_{i=1}^j u_i^{\beta-1}\,\mathrm{d} u_1\cdots\,\mathrm{d} u_j.
\end{equation}
We extend $f$ by zero outside its support.
Since $u^{\beta-1}$ is integrable near zero, differentiation under
the integral shows that $\mathrm{I}_{\beta,j}f$ is smooth.
On $[0,\infty)^j$ it vanishes when $v_1+\cdots+v_j\ge\tau$,
and smooth cutoffs in the negative coordinate directions give a
compactly supported smooth extension to $\mathbb{R}^j$.

For a smooth function $\varphi$ satisfying $\varphi(v)=0$ for all
sufficiently large $v$, define
\begin{equation}\label{eq:fractional-derivative}
 (\mathrm{D}_\beta\varphi)(v)
 =-\frac{1}{\Gamma(1-\beta)}
   \int_0^\infty \varphi'(v+u)u^{-\beta}\,\mathrm{d}u.
\end{equation}
For $j$ variables, $\mathrm{D}_\beta^{[j]}$ means applying
\eqref{eq:fractional-derivative} once in every variable.
In dimension zero both $\mathrm{I}_{\beta,0}$
and $\mathrm{D}_\beta^{[0]}$ are the identity on numbers.

\begin{lemma}\label{lem:fractional-inverse}
For $j\ge1$, let $f$ be a real smooth function with compact
support in $\mathcal T_j$, and put $F=\mathrm I_{\beta,j}f$.
For $v_1,\ldots,v_j\ge0$,
\begin{equation}\label{eq:fractional-inverse}
 (\mathrm{D}_\beta^{[j]}F)(v_1,\ldots,v_j)=f(v_1,\ldots,v_j).
\end{equation}
For $j\ge0$, let $f_{j+1}\in C_c^\infty(\mathcal T_{j+1})$
and put $F_{j+1}=\mathrm I_{\beta,j+1}f_{j+1}$. Then
\begin{equation}\label{eq:fractional-face}
 F_{j+1}(v_1,\ldots,v_j,0)
   =\bigl(\mathrm{I}_{\beta,j}(T_\beta f_{j+1})\bigr)(v_1,\ldots,v_j).
\end{equation}
Let $H$ admit a smooth compactly supported extension to
$\mathbb{R}^j$. By Fourier inversion, we may write
\begin{equation*}
 H(v_1,\ldots,v_j)
 =\int_{\mathbb{R}^j}\Phi(u_1,\ldots,u_j)
   e^{-\sum_{r=1}^j(1+iu_r)v_r}
   \,\mathrm{d}u_1\cdots\,\mathrm{d}u_j
 \qquad(v_1,\ldots,v_j\ge0),
\end{equation*}
where $\Phi$ is smooth and rapidly decreasing.
Then
\begin{equation}\label{eq:fractional-Fourier}
(\mathrm{D}_\beta^{[j]}H)(v_1,\ldots,v_j)
  =\int_{\mathbb{R}^j}\Phi(u_1,\ldots,u_j)
         \prod_{r=1}^j(1+iu_r)^\beta\,
         e^{-\sum_{r=1}^j(1+iu_r)v_r}\,\mathrm{d} u_1\cdots\,\mathrm{d} u_j.
\end{equation}
The powers in \eqref{eq:fractional-Fourier} use the argument between
$-\pi/2$ and $\pi/2$ on the right half plane.
\end{lemma}

\begin{proof}
It suffices to verify the identities in one variable and then
apply them in each coordinate. The beta integral gives
\begin{equation*}
 \frac1{\Gamma(\beta)\Gamma(1-\beta)}
 \int_0^r u^{-\beta}(r-u)^{\beta-1}\,\mathrm{d} u=1\qquad(r>0).
\end{equation*}
Substituting \eqref{eq:fractional-cumulative} into
\eqref{eq:fractional-derivative} and grouping the two integration
variables by their sum therefore gives
\begin{equation*}
 \mathrm D_\beta\mathrm I_{\beta,1}f(v)
      =-\int_0^\infty f'(v+r)\,\mathrm{d} r=f(v).
\end{equation*}
This proves
\eqref{eq:fractional-inverse}.
Setting $v_{j+1}=0$ in the formula
\eqref{eq:fractional-cumulative} for $F_{j+1}$ and integrating
first with respect to $u_{j+1}$ gives \eqref{eq:fractional-face}.

For $\operatorname{Re} w>0$, the gamma integral gives
\begin{equation*}
 \frac1{\Gamma(1-\beta)}
       \int_0^\infty e^{-wu}u^{-\beta}\,\mathrm{d} u=w^{\beta-1},
 \qquad
 \mathrm D_\beta(e^{-wv})=w^\beta e^{-wv}.
\end{equation*}
The identity for complex $w$ follows by analytic continuation
from positive real $w$. Applying it in every coordinate proves
\eqref{eq:fractional-Fourier}.
\end{proof}

For the family from Lemma~\ref{lem:weighted-cancellation}, take
$F_j=\mathrm{I}_{\beta,j}f_j$. Equations \eqref{eq:fractional-inverse}
and \eqref{eq:fractional-face} show that applying
$\mathrm{D}_\beta^{[j]}$ to the function
\begin{equation*}
 (v_1,\ldots,v_j)\longmapsto F_j(v_1,\ldots,v_j)+F_{j+1}(v_1,\ldots,v_j,0)
\end{equation*}
gives
\begin{equation*}
 f_j(v_1,\ldots,v_j)+\frac{1}{\Gamma(\beta)}
 \int_0^\infty f_{j+1}(v_1,\ldots,v_j,u)u^{\beta-1}\,\mathrm{d} u.
\end{equation*}
This function vanishes whenever one of $v_1,\ldots,v_j$ is zero.

\section{Divisor sums and moment estimates}\label{sec:mechanism}

We combine divisor sums indexed by subsets of different sizes
before squaring, following Goldston and
Y{\i}ld{\i}r{\i}m~\cite{GoldstonYildirim2005}.
We first define the weights and show how a prime value above
$X^\tau$ allows us to remove one divisor variable.
Using the correlation estimates proved in later sections, we
derive the second and fourth moment estimates and control the
contribution from prime values.
Cauchy--Schwarz then gives a lower bound for the required count.
The moment calculation applies to both families of functions
constructed in Section~\ref{sec:functions}.

\subsection{The divisor sums and the prime condition}

Let $\mathcal N_X$ be a finite set of integers and
$\mathcal A_X$ a finite index set.
For each $a\in\mathcal A_X$, let
$u_a:\mathcal N_X\to\mathbb Z$ be an integer-valued function.
In our applications, these functions are shifts $n+b$ or
primitive linear forms $cn+b$.
For fixed $X$, repeated occurrences of an index $a$ in different
factors refer to the same function $u_a$.
The smooth functions defining the divisor sums and the maximum
dimension $k$ are fixed independently of $X$, while
$\mathcal A_X$ and the functions $u_a$ may depend on $X$.

Let $Q$ be a positive integer and let $\mu$ be the M\"obius function.
Let $H$ be a function on $[0,\infty)^j$ that vanishes when
the sum of its arguments exceeds a fixed bound $\sigma_H\ge0$.
For a tuple $\mathbf a=(a_1,\ldots,a_j)$ of distinct labels,
define the divisor sum
\begin{equation}\label{eq:divisor-definition}
 D_H^Q(n,\mathbf a)=
 \sum_{\substack{d_i\ge1,\ d_i\mid u_{a_i}(n)\ (1\le i\le j)\\
                  (d_1\cdots d_j,Q)=1}}
 \mu(d_1)\cdots\mu(d_j)
 H\left(\frac{\log d_1}{\log X},\ldots,
         \frac{\log d_j}{\log X}\right).
\end{equation}
The support condition gives $d_1\cdots d_j\le X^{\sigma_H}$
for every nonzero summand.
Thus only finitely many tuples $(d_1,\ldots,d_j)$ contribute,
even if some of the values $u_{a_i}(n)$ are zero.
We use ordinary integer divisibility for negative values.
In dimension zero, $D_H^Q=H$.
For symmetric $H$, the divisor sum depends only on the set
$\mathcal U=\{a_1,\ldots,a_j\}$, so we write $D_H^Q(n,\mathcal U)$.

Take the cumulative functions $F_j$ from \eqref{eqcumulative}, with
$F_{k+1}=0$, and define
\begin{equation}\label{eq:Z-definition}
 Z(n)=\sum_{j=0}^k\ \sum_{\substack{\mathcal U\subseteq\mathcal A_X\\
                                  |\mathcal U|=j}}
                         D_{F_j}^Q(n,\mathcal U).
\end{equation}
For $a\in\mathcal A_X$, set
\begin{equation*}
 \widetilde F_j=F_j+F_{j+1}(\cdot,0),\qquad
 Z_a(n)=\sum_{j=0}^k
       \sum_{\substack{\mathcal U\subseteq\mathcal A_X\setminus\{a\}\\
                       |\mathcal U|=j}}
                   D_{\widetilde F_j}^Q(n,\mathcal U).
\end{equation*}
To bound the contribution from a prime value of $u_a(n)$, we introduce
a one-variable divisor sum whose square is nonnegative and equals one
whenever $u_a(n)$ is a prime greater than $X^\tau$. Choose a real function
$G\in C_c^\infty(\mathbb R)$ with $G(0)=1$ and $G(u)=0$ for $u\ge\tau$.
If $u_a(n)$ is a prime greater than $X^\tau$, the support restriction
leaves only the divisor $1$, so $D_G^Q(n,a)=G(0)=1$.
Thus $D_G^Q(n,a)^2$ bounds the indicator of this event.
The corresponding constant in the moment calculation is
\begin{equation}\label{eq:cG}
 c_G=\int_0^\infty |G'(u)|^2\,\mathrm d u>0.
\end{equation}

The following lemma combines this weight with the identity obtained
by removing the coordinate corresponding to $a$.
\begin{lemma}\label{lem:deletion}
If $u_a(n)$ is a prime greater than $X^\tau$, then
\begin{equation}\label{eq:deletion-exact}
 Z(n)=Z_a(n),\qquad D_G^Q(n,a)=1.
\end{equation}
Here $D_G^Q(n,a)$ is defined by \eqref{eq:divisor-definition}
with $j=1$, $H=G$ and $a_1=a$. Consequently, the nonnegative function
\begin{equation}\label{eq:U-definition}
 U(n)=\sum_{a\in\mathcal A_X}D_G^Q(n,a)^2Z_a(n)^2
\end{equation}
satisfies
\begin{equation}\label{eq:U-bound}
 Z(n)^2\mathbf1_{\{\exists a\in\mathcal A_X,\ u_a(n)\in\mathcal P,\ u_a(n)>X^\tau\}}
 \le U(n).
\end{equation}
\end{lemma}

\begin{proof}
Write $u_a(n)=p>X^\tau$. Its divisors are $1$ and $p$, and the
support of $F_{j+1}$ excludes the latter. Hence, for $a\notin\mathcal U$ with $|\mathcal U|=j$,
\begin{equation*}
 D_{F_{j+1}}^Q(n,\mathcal U\cup\{a\})
       =D_{F_{j+1}(\cdot,0)}^Q(n,\mathcal U).
\end{equation*}
Split the subsets $\mathcal U\subseteq\mathcal A_X$ in
\eqref{eq:Z-definition} into those containing $a$ and those
not containing $a$. Combining the terms for $\mathcal U$ and
$\mathcal U\cup\{a\}$ gives $Z=Z_a$. The same argument gives
$D_G^Q(n,a)=G(0)=1$, proving \eqref{eq:deletion-exact}.
On the event in \eqref{eq:U-bound}, the corresponding summand of
\eqref{eq:U-definition} equals $Z(n)^2$. All other summands are
nonnegative, which proves the inequality.
\end{proof}

\subsection{Mixed correlations}
\label{subsec:patterns-constants}

Consider a product of $s\le4$ divisor sums of dimensions
$j_1,\ldots,j_s$. Its coordinate positions form the set
\begin{equation*}
 \mathcal G=\{(\nu,i)\mid 1\le\nu\le s,\ 1\le i\le j_\nu\}.
\end{equation*}
An index $\gamma=(\nu,i)$ specifies the $i$th coordinate of the
$\nu$th factor. Each such position has its own divisor variable
$d_\gamma=d_{\nu,i}$, even when two positions carry the same label.
Partition $\mathcal G$ into disjoint subsets
$\mathcal M_1,\ldots,\mathcal M_t$, each consisting of all coordinate
occurrences carrying the same label. Let $\kappa(\nu,i)$ denote
the index $h$ of the subset $\mathcal M_h$ containing $(\nu,i)$.
We call this partition the \emph{equality pattern}. Thus $t$ is the number
of distinct labels in the product. Since each label occurs at most
once in each factor, $|\mathcal M_h|\le s$ for every $h$.
We call $\mathcal M_h$ a singleton if $|\mathcal M_h|=1$ and a pair
if $|\mathcal M_h|=2$.

The mixed correlation formulas in
Sections~\ref{sec:conditional}--\ref{sec:squares-correlations}
involve a real constant $C_{\kappa,\beta}(H_1,\ldots,H_s)$,
depending on the functions, $\beta$ and the equality pattern.
Its Fourier integral representation is given in
\eqref{eq:explicit-pattern-constant}.

Suppose that each $\mathcal M_h$ is a singleton or a pair.
Let $r$ be the number of pairs, and set $x_h=0$ whenever
$\mathcal M_h$ is a singleton. Then
\begin{equation}\label{eq:derivative-rule}
 C_{\kappa,\beta}(H_1,\ldots,H_s)
  =\int_{[0,\infty)^r}
       \prod_{\nu=1}^s
       H_\nu^{[\beta]}
         \bigl((x_{\kappa(\nu,i)})_{i=1}^{j_\nu}\bigr)
       \prod_{\substack{1\le h\le t\\|\mathcal M_h|=2}}
             \frac{x_h^{\beta-1}}{\Gamma(\beta)}
             \,\mathrm d x_h,
\end{equation}
where, for a function $H(v_1,\ldots,v_j)$ of $j$ variables, we define
\begin{equation*}
 H^{[1]}=(-1)^j\frac{\partial^j H}{\partial v_1\cdots\partial v_j},
 \qquad
 H^{[1/2]}=\mathrm D_{1/2}^{[j]}H,
\end{equation*}
with the latter operator defined in
\eqref{eq:fractional-derivative}.
Both operators act as the identity in dimension zero.
Only the variables corresponding to pairs are integrated.
When $r=0$, the right-hand side is the product
$\prod_{\nu=1}^s H_\nu^{[\beta]}(0,\ldots,0)$,
with scalar factors left unchanged.

For $\beta=1$, we derive \eqref{eq:derivative-rule} using the
Fourier calculation in the proof of
Green and Tao~\cite[Lemma~D.2]{GreenTao2010};
see the end of the proof of Lemma~\ref{lem:conditional}.
For $\beta=1/2$, the corresponding calculation is given at the
end of the proof of Lemma~\ref{lem:s2-correlation}, yielding
\eqref{eq:s2-coordinate-rule}.

\subsection{The second and fourth moments}
\label{subsec:three-moments}

Fix $\beta\in\{1, 1/2\}$, $\lambda>0$, and a family from
Section~\ref{sec:functions}. Write $T_1=T$ and
$\norm{\,\cdot\,}_{2,1}=\norm{\,\cdot\,}_2$. Set
\begin{equation*}
 F_j=\mathrm I_{\beta,j}f_j,\qquad
 \widetilde F_j=F_j+F_{j+1}(\cdot,0),\qquad
 h_j=f_j+T_\beta f_{j+1},
\end{equation*}
where $\mathrm I_{1,j}$ is defined by \eqref{eqcumulative}. Equations \eqref{eqmixedderivative},
\eqref{eqfacederivative}, \eqref{eq:fractional-inverse} and
\eqref{eq:fractional-face} give
\begin{equation*}
 F_j^{[\beta]}=f_j,\qquad \widetilde F_j^{[\beta]}=h_j.
\end{equation*}
For $j\ge1$, both $f_j$ and $h_j$ vanish whenever at least one
of their variables is zero.

Define $Z$, $Z_a$ and $U$ by the preceding formulas.
The proposition below and its proof remain valid if $D_H^Q$
is replaced throughout by $D_H^{(2)}$.
With $G$ chosen for the application, set $\alpha_j=\lambda^j/j!$
and $c_G=\norm{G^{[\beta]}}_{2,\beta}^2$. Put
\begin{equation*}
 w=\sum_{j=0}^k\alpha_j\norm{f_j}_{2,\beta}^2
 \qquad\text{and}\qquad
 v=\lambda\sum_{j=0}^k\alpha_j\norm{h_j}_{2,\beta}^2.
\end{equation*}
For $\beta=1$, the quantities $w$, $v$ and $c_G$ agree with
those in \eqref{eqwv} and \eqref{eq:cG}.
We also write
\begin{equation*}
 \mathbb E_X H=\sum_{n\in\mathcal N_X}\omega_X(n)H(n),
 \qquad \omega_X(n)\ge0.
\end{equation*}
The following proposition gives the required moment estimates
for both values of $\beta$ and the three averages used below.

\begin{proposition}\label{prop:common-moments}
Suppose that $R_X\to\infty$ and that $m_X=|\mathcal A_X|$ satisfies
\begin{equation}\label{eq:m-R}
 \frac{m_X}{R_X}\to\lambda.
\end{equation}
Let $\varepsilon_X\ge0$ tend to zero, and let
$\xi_X(\mathcal T)\ge0$ be a function of finite sets of labels,
with $\xi_X(\emptyset)=1$. Assume that, for every product in the
expansions of $Z^2$, $U$ and $Z^4$,
\begin{equation}\label{eq:abstract-correlation}
 \mathbb E_X\prod_{\nu=1}^s
    D_{H_\nu}^Q(n,\mathcal U_\nu)
  =R_X^{-t}\left(
       \xi_X(\mathcal U_1\cup\cdots\cup\mathcal U_s)
           C_{\kappa,\beta}(H_1,\ldots,H_s)+O(\varepsilon_X)\right),
\end{equation}
where $t=|\mathcal U_1\cup\cdots\cup\mathcal U_s|$.
Here $C_{\kappa,\beta}$ is a finite real constant depending only
on the fixed functions, $\beta$ and the equality pattern.
It is given by \eqref{eq:derivative-rule} when each
$\mathcal M_h$ is a singleton or a pair.
The error is uniform in the actual labels. Assume also that, for
every fixed $t$ occurring in these expansions,
\begin{equation}\label{eq:abstract-average}
 \sum_{\substack{a_1,\ldots,a_t\in\mathcal A_X\\
                 a_1,\ldots,a_t\ {\rm distinct}}}
       \xi_X(\{a_1,\ldots,a_t\})=m_X^t(1+o(1)).
\end{equation}
Then
\begin{equation}\label{eq:common-moments}
 \mathbb E_X Z^2=w+o(1),\qquad
 \mathbb E_X Z^4=O(1),\qquad
 \mathbb E_X U=c_Gv+o(1).
\end{equation}
With the functions, dimensions and $\lambda$ fixed, the conclusions
are uniform if $R_X\to\infty$ and $\varepsilon_X\to0$ uniformly,
and \eqref{eq:m-R}, \eqref{eq:abstract-correlation} and
\eqref{eq:abstract-average} hold uniformly.
\end{proposition}

\begin{proof}
Fix the dimensions and an equality pattern with subsets
$\mathcal M_1,\ldots,\mathcal M_t$.
Assigning distinct labels to these subsets gives at most
$m_X^t$ choices. Thus, by \eqref{eq:m-R}, the errors in
\eqref{eq:abstract-correlation} sum to
\begin{equation}\label{eq:pattern-error}
 O\bigl(m_X^tR_X^{-t}\varepsilon_X\bigr)=O(\varepsilon_X).
\end{equation}
Since there are at most four factors, each of dimension at most
$k$, only finitely many dimensions and equality patterns occur.
Each subset of size $r$ occurs $r!$ times in the ordered sum
in \eqref{eq:abstract-average}. Hence
\begin{equation}\label{eq:common-subset-average}
 R_X^{-r}\sum_{\substack{\mathcal T\subseteq\mathcal A_X\\|\mathcal T|=r}}
                 \xi_X(\mathcal T)
 =\frac{(m_X/R_X)^r}{r!}(1+o(1))
 \to\frac{\lambda^r}{r!}.
\end{equation}

Expanding the square in \eqref{eq:Z-definition}, we obtain
\begin{equation*}
 \mathbb E_X Z^2
 =\sum_{j,j'=0}^k
   \sum_{\substack{\mathcal U,\mathcal U'\subseteq\mathcal A_X\\
                   |\mathcal U|=j,\ |\mathcal U'|=j'}}
     \mathbb E_X\bigl(
    D_{F_j}^Q(n,\mathcal U)
    D_{F_{j'}}^Q(n,\mathcal U')\bigr).
\end{equation*}
If $\mathcal U\ne\mathcal U'$, a label in
$\mathcal U\mathbin{\triangle}\mathcal U'$ occurs exactly once.
In \eqref{eq:derivative-rule}, its coordinate is set equal to
zero in $f_j$ or $f_{j'}$. That function vanishes whenever one of its variables is zero,
so the constant is zero.
If $\mathcal U=\mathcal U'$ has size $j$, every label occurs
twice, and
\begin{equation}\label{eq:explicit-diagonal-constants}
 C_{\kappa,\beta}(F_j,F_j)=\norm{f_j}_{2,\beta}^2.
\end{equation}
Using \eqref{eq:pattern-error} and \eqref{eq:explicit-diagonal-constants},
we conclude that
\begin{equation}\label{eq:common-second-main}
 \mathbb E_X Z^2
 =\sum_{j=0}^k R_X^{-j}\norm{f_j}_{2,\beta}^2
       \sum_{\substack{\mathcal U\subseteq\mathcal A_X\\|\mathcal U|=j}}
                  \xi_X(\mathcal U)+O(\varepsilon_X)
 =w+o(1),
\end{equation}
where the last equality follows from \eqref{eq:common-subset-average}.

Next expand \eqref{eq:U-definition} as
\begin{equation*}
 \mathbb E_X U
 =\sum_{a\in\mathcal A_X}\sum_{j,j'=0}^k
   \sum_{\substack{\mathcal U,\mathcal U'\subseteq\mathcal A_X\setminus\{a\}\\
                   |\mathcal U|=j,\ |\mathcal U'|=j'}}
       \mathbb E_X\bigl(
    D_G^Q(n,a)^2
    D_{\widetilde F_j}^Q(n,\mathcal U)
    D_{\widetilde F_{j'}}^Q(n,\mathcal U')\bigr).
\end{equation*}
The two occurrences of $a$ in the copies of $G$ form a pair.
If $\mathcal U\ne\mathcal U'$, a label in their symmetric
difference occurs exactly once. Its coordinate is set equal
to zero in $h_j$ or $h_{j'}$, so the constant vanishes.
If $\mathcal U=\mathcal U'$ has size $j$, all $j+1$ labels
occur twice, and \eqref{eq:derivative-rule} gives
\begin{equation}\label{eq:paired-event-constant}
 C_{\kappa,\beta}(G,G,\widetilde F_j,\widetilde F_j)
       =c_G\norm{h_j}_{2,\beta}^2.
\end{equation}
Hence, by \eqref{eq:pattern-error} and \eqref{eq:paired-event-constant},
\begin{equation}\label{eq:common-U-main}
 \mathbb E_X U
 =c_G\sum_{j=0}^k R_X^{-(j+1)}\norm{h_j}_{2,\beta}^2
       \sum_{a\in\mathcal A_X}
       \sum_{\substack{\mathcal U\subseteq\mathcal A_X\setminus\{a\}\\
                       |\mathcal U|=j}}
            \xi_X(\mathcal U\cup\{a\})+O(\varepsilon_X).
\end{equation}
A set $\mathcal T$ of size $j+1$ occurs once for each choice
$a\in\mathcal T$. Therefore \eqref{eq:common-subset-average} yields
\begin{equation}\label{eq:common-distinguished-count}
\begin{aligned}
 &R_X^{-(j+1)}\sum_{a\in\mathcal A_X}
       \sum_{\substack{\mathcal U\subseteq\mathcal A_X\setminus\{a\}\\
                       |\mathcal U|=j}}
             \xi_X(\mathcal U\cup\{a\})\\
 &\qquad\qquad\qquad=(j+1)R_X^{-(j+1)}
       \sum_{\substack{\mathcal T\subseteq\mathcal A_X\\|\mathcal T|=j+1}}
             \xi_X(\mathcal T)
       \to\frac{\lambda^{j+1}}{j!}.
\end{aligned}
\end{equation}
Inserting \eqref{eq:common-distinguished-count} into
\eqref{eq:common-U-main} proves $\mathbb E_X U=c_Gv+o(1)$.

Finally, expand $Z^4$ and fix the dimensions and equality pattern
of a term. The corresponding constant $C_{\kappa,\beta}$ is finite
and independent of the actual labels. Since $\xi_X\ge0$,
\eqref{eq:abstract-correlation} gives
\begin{equation}\label{eq:fourth-correlation-bound}
\left|\mathbb E_X\prod_{\nu=1}^4
    D_{F_{|\mathcal U_\nu|}}^Q(n,\mathcal U_\nu)\right|
 \ll R_X^{-t}\left\{
        \xi_X(\mathcal U_1\cup\cdots\cup\mathcal U_4)
          +\varepsilon_X\right\}.
\end{equation}
Summing \eqref{eq:fourth-correlation-bound} over distinct choices of labels for $\mathcal M_1,\ldots,\mathcal M_t$ bounds the contribution of this pattern, up to a constant factor, by
\begin{equation}\label{eq:common-fourth-pattern}
 R_X^{-t}
 \sum_{\substack{a_1,\ldots,a_t\in\mathcal A_X\\
                 a_1,\ldots,a_t\ {\rm distinct}}}
       \xi_X(\{a_1,\ldots,a_t\})
       +O\bigl((m_X/R_X)^t\varepsilon_X\bigr)\ll1.
\end{equation}
The last bound follows from
\eqref{eq:m-R} and \eqref{eq:abstract-average}.
Summing \eqref{eq:common-fourth-pattern} over the finitely many
patterns gives $\mathbb E_X Z^4=O(1)$. Together with
\eqref{eq:common-second-main} and the limit obtained from
\eqref{eq:common-U-main}, this proves \eqref{eq:common-moments}.
\end{proof}

We apply Proposition~\ref{prop:common-moments} in three settings.
In Section~\ref{sec:conditional}, we average over integers in
a residue class and take $R_X=\rho\log X$ and
$\xi_X(\mathcal T)=1$.
In Section~\ref{sec:prime-average}, we use a prime-weighted
average and take $R_X=\log X$ and
$\xi_X(\mathcal T)=\mathfrak S(\{0\}\cup\mathcal T)$.
In Section~\ref{sec:squares-correlations}, we use the divisor
sums for sums of two squares, average over integers in a residue
class, and take $R_X=R_2$ and $\xi_X(\mathcal T)=1$.
In each case, we verify \eqref{eq:m-R},
\eqref{eq:abstract-correlation} and \eqref{eq:abstract-average}
to obtain the moment estimates \eqref{eq:common-moments}.

\subsection{A lower bound for the count}

We now use the weighted estimates to obtain a lower bound for
the count. Let $\mathcal H_X$ be the set to be counted and
$\mathcal B_X$ an exceptional set.
In the prime applications, $\mathcal H_X$ consists of integers
for which none of the specified expressions is prime, while
$\mathcal B_X$ contains those for which at least one of these
expressions is a prime at most $X^\tau$.
In the application to sums of two squares, $\mathcal H_X$
consists of integers for which none of the specified expressions
belongs to $\mathcal S_2$, and $\mathcal B_X$ is empty.

The following lemma combines the moment estimates with
Cauchy--Schwarz to obtain a positive lower bound for
$\mathbb E_X\mathbf1_{\mathcal H_X}$.

\begin{lemma}\label{lem:mass}
Let $w$, $v$ and $c_G$ be as defined before
Proposition~\ref{prop:common-moments}.
Suppose that $w>0$, that \eqref{eq:common-moments} holds,
and that $c_G \cdot v<w/16$.
Put $W=Z^2/w$. Let $\mathcal H_X\subseteq\mathcal N_X$
be the set to be counted and $\mathcal B_X\subseteq\mathcal N_X$
an exceptional set. Assume that
\begin{equation}\label{eq:mass-pointwise}
 W\mathbf1_{\mathcal H_X}
       \ge W-U/w-W\mathbf1_{\mathcal B_X}.
\end{equation}
If $\mathbb E_X\mathbf1_{\mathcal B_X}=o(1)$, then there is a
fixed $M\ge1$ such that, for all sufficiently large $X$,
\begin{equation*}
 \mathbb E_XW^2\le M,\qquad
 \mathbb E_X(W\mathbf1_{\mathcal H_X})\ge\frac12,\qquad
 \mathbb E_X\mathbf1_{\mathcal H_X}\ge\frac1{4M}.
\end{equation*}
\end{lemma}

\begin{proof}
By \eqref{eq:common-moments},
\begin{equation*}
 \mathbb E_XW=1+o(1),\qquad
 \mathbb E_X(U/w)=c_Gv/w+o(1),\qquad
 \mathbb E_XW^2=\mathbb E_XZ^4/w^2\le M
\end{equation*}
for some fixed $M\ge1$. Cauchy--Schwarz gives
\begin{equation*}
 \mathbb E_X(W\mathbf1_{\mathcal B_X})
 \le(\mathbb E_XW^2)^{1/2}
       (\mathbb E_X\mathbf1_{\mathcal B_X})^{1/2}=o(1).
\end{equation*}
Averaging \eqref{eq:mass-pointwise}, we obtain
$\mathbb E_X(W\mathbf1_{\mathcal H_X})
 \ge1-c_Gv/w+o(1)\ge1/2$ for large $X$.
Another application of Cauchy--Schwarz gives
\begin{equation*}
 \mathbb E_X\mathbf1_{\mathcal H_X}
 \ge\frac{\bigl(\mathbb E_X(W\mathbf1_{\mathcal H_X})\bigr)^2}
           {\mathbb E_XW^2}
 \ge\frac1{4M},
\end{equation*}
completing the proof of the lemma.
\end{proof}

\section{Correlations for linear forms with large shifts}\label{sec:conditional}

We now prove the correlation estimates needed to apply
Proposition~\ref{prop:common-moments} to linear forms.
We average on a residue class and allow the forms $a_i n+b_i$
to vary with $X$, subject to $1\le a_i\le A$ and $|b_i|\le DX$,
where $A,D>0$ are fixed. The error must be uniform in these
coefficients, since the moment calculation sums over many
choices of forms. The proof uses the correlation and Fourier
methods in
\cite{GoldstonYildirim2005,GreenTao2010,Maynard2015,OpenAI2026}.

We first expand the divisor sums and count the simultaneous
congruences. Fourier inversion then separates the divisor
variables and gives an Euler product. We compare its local
factors with zeta factors. Two distinct forms can have the same
root only at a prime dividing $a_i b_j-a_j b_i$; a bound for
these primes will make the comparison uniform even when the
constant terms have size $O(X)$. After evaluating the product,
we identify the constant in the correlation formula and check
the hypotheses of Proposition~\ref{prop:common-moments}.

\subsection{The product of small primes}

For sufficiently large $X$, put
\begin{equation}\label{eq:pre-parameters}
 y=\frac{\log X}{\sqrt{\log\log X}},\qquad
 Q=\prod_{p\le y}p,\qquad
 \rho=\frac{\varphi(Q)}Q=\prod_{p\le y}\left(1-\frac1p\right).
\end{equation}
We shall use
\begin{equation}\label{eq:Q-estimates}
 Q=X^{o(1)},\qquad \frac Q{\log X}\to\infty,\qquad
 \rho\asymp\frac1{\log y},\qquad \rho\log X\to\infty.
\end{equation}
Indeed, the prime number theorem gives
\begin{equation*}
\log Q=\sum_{p\le y}\log p\sim y=o(\log X).
\end{equation*}
It also gives $\log Q-\log\log X\to\infty$, which proves
the first two assertions. Mertens' product estimate gives
$\rho\asymp1/\log y$, and $\log y\sim\log\log X$ then
gives the last assertion. Thus the modulus is small enough
for counting in a residue class, while $\rho\log X$ still
tends to infinity.

Fix real numbers $0<c_1<c_2$.
For a residue $r$ modulo $Q$, define
\begin{equation}\label{eq:conditional-average}
 \mathbb E_r H
 =\frac{Q}{(c_2-c_1)X}
  \sum_{\substack{c_1X<n\le c_2X\\n\equiv r\,(\mathrm{mod}\,Q)}}H(n).
\end{equation}
There are $(c_2-c_1)X/Q+O(1)$ integers in this class.
The normalization therefore gives
$\mathbb E_r1=1+O(Q/X)=1+o(1)$, uniformly in $r$.

\subsection{The uniform correlation formula}

We use $D_H^Q$ from \eqref{eq:divisor-definition}, with the
functions $u_a(n)$ now taken to be primitive linear forms.
We call $H:[0,\infty)^j\to\mathbb R$ smoothly extendible if
it extends to a function in $C_c^\infty(\mathbb R^j)$.
The cumulative functions from Section~\ref{sec:functions}
have this property.

We first describe the constant
$C_{\kappa,\beta}(H_1,\ldots,H_s)$ from
Section~\ref{subsec:patterns-constants}. This also supplies the
Fourier formula used in the proof below. Let
$H_1,\ldots,H_s$ be real smoothly extendible functions of dimensions
$j_1,\ldots,j_s$, and use the coordinate set $\mathcal G$ and its partition into subsets
$\mathcal M_1,\ldots,\mathcal M_t$ from
Section~\ref{subsec:patterns-constants}. Put $M=\sum_\nu j_\nu$.
For each $j_\nu>0$, choose a real smooth compactly supported extension
$\widetilde H_\nu$ to $\mathbb R^{j_\nu}$. Associate a real
Fourier variable $u_{\nu,\ell}$ with each coordinate
$\ell=1,\ldots,j_\nu$, and define
\begin{equation*}
 \Phi_\nu(u_{\nu,1},\ldots,u_{\nu,j_\nu})=(2\pi)^{-j_\nu}
 \int_{\mathbb R^{j_\nu}}
 e^{v_1+\cdots+v_{j_\nu}}
 \widetilde H_\nu(v_1,\ldots,v_{j_\nu})
 \exp\left(i\sum_{\ell=1}^{j_\nu}u_{\nu,\ell}v_\ell\right)
 \,\mathrm d v_1\cdots\mathrm d v_{j_\nu}.
\end{equation*}
The factor $e^{v_1+\cdots+v_{j_\nu}}$ will give a negative
real part in the exponential after Fourier inversion. When we
substitute $v_i=\log d_i/\log X$, this will ensure absolute
convergence of the divisor series.
Repeated integration by parts gives, for every fixed $N$,
\begin{equation*}
 \left|\Phi_\nu(u_{\nu,1},\ldots,u_{\nu,j_\nu})\right|
 \ll_N
 \left(1+\max_{1\le\ell\le j_\nu}|u_{\nu,\ell}|\right)^{-N}.
\end{equation*}
For $v_1,\ldots,v_{j_\nu}\ge0$, Fourier inversion therefore gives
\begin{equation}\label{eqfourier}
H_\nu(v_1,\ldots,v_{j_\nu}) =
 \int_{\mathbb R^{j_\nu}}
 \Phi_\nu(u_{\nu,1},\ldots,u_{\nu,j_\nu})
 \exp\left(
   -\sum_{\ell=1}^{j_\nu}(1+iu_{\nu,\ell})v_\ell
 \right)
 \,\mathrm d u_{\nu,1}\cdots\mathrm d u_{\nu,j_\nu}.
\end{equation}
For this Fourier representation, see
Green and Tao~\cite[eq.~(D.2)]{GreenTao2010}.

There are $M=\sum_{\nu=1}^s j_\nu$ Fourier variables in total.
Define their joint weight by
\begin{equation*}
\Phi(u_{1,1},\ldots,u_{1,j_1},\ldots,
              u_{s,1},\ldots,u_{s,j_s})
=
 \prod_{\nu:j_\nu>0}
     \Phi_\nu(u_{\nu,1},\ldots,u_{\nu,j_\nu})
 \prod_{\nu:j_\nu=0}H_\nu.
\end{equation*}
For a coordinate position $\gamma=(\nu,\ell)$, write $u_\gamma=u_{\nu,\ell}$ and $w_\gamma=w_{\nu,\ell}=1+iu_{\nu,\ell}$.
We use $\boldsymbol u$ to denote this list of $M$ real
coordinates, and $\mathrm d\boldsymbol u$ for their product
Lebesgue measure.

For $\beta\in\{1,1/2\}$ and $q\ge1$, define
\begin{equation}\label{eq:group-kernel-beta}
 K_{q,\beta}(w_1,\ldots,w_q)
   =\prod_{\emptyset\ne J\subseteq\{1,\ldots,q\}}
       \left(\sum_{i\in J}w_i\right)^{\beta(-1)^{|J|+1}}.
\end{equation}
Here $q$ is the number of occurrences of one index.
For $\beta=1$, this is the kernel in
\cite[Definition~D.1]{GreenTao2010}.
Since $w_i=1+iu_i$, every nonempty set $J$ satisfies
\begin{equation*}
 \operatorname{Re}\left(\sum_{i\in J}w_i\right)=|J|\ge1.
\end{equation*}
For $\beta=1/2$, we choose each square root to have positive
real part. There are $2^{q-1}$ numerator factors, and each
denominator factor has absolute value at least one. Hence
\begin{equation*}
 |K_{q,\beta}(1+iu_1,\ldots,1+iu_q)|
 \ll_{q,\beta}(1+\max_i|u_i|)^{\beta 2^{q-1}}.
\end{equation*}
We define
\begin{equation}\label{eq:explicit-pattern-constant}
 C_{\kappa,\beta}(H_1,\ldots,H_s)
 =\int_{\mathbb R^M}\Phi(\boldsymbol u)
      \prod_{h=1}^t K_{|\mathcal M_h|,\beta}
        \bigl((1+iu_\gamma)_{\gamma\in\mathcal M_h}\bigr)
      \,\mathrm d\boldsymbol u.
\end{equation}
For $M=0$, this is the product of the scalar factors.
The polynomial bound above and the rapid decay of $\Phi$
give absolute convergence.
Since the functions $H_\nu$ are real, complex conjugation
and the change of variables $\boldsymbol u\mapsto-\boldsymbol u$
show that $C_{\kappa,\beta}$ is real.
In this section, we take $\beta=1$.

\Needspace{10\baselineskip}
\begin{lemma}\label{lem:conditional}
Fix nonnegative integers $j_1,\ldots,j_s$, real smoothly
extendible functions $H_\nu$ of $j_\nu$ variables, and
nonnegative support bounds $\sigma_\nu$.
Assume that $H_\nu$ vanishes when the sum of its nonnegative
arguments exceeds $\sigma_\nu$, and that
\begin{equation*}
 \sigma=\sum_{\nu=1}^s\sigma_\nu<1.
\end{equation*}
Take $\sigma_\nu=0$ when $j_\nu=0$.

Fix positive constants $A,D$ and an equality pattern $\kappa$
with subsets $\mathcal M_1,\ldots,\mathcal M_t$.
Let the indices $1,\ldots,t$ correspond to distinct primitive
linear forms
\begin{equation*}
 u_h(n)=a_hn+b_h,\qquad 1\le a_h\le A,\qquad |b_h|\le DX,
\end{equation*}
with integer coefficients. Assume that
$\gcd(a_hr+b_h,Q)=1$ for every $h$.
The occurrence $(\nu,i)$ corresponds to the form
$u_{\kappa(\nu,i)}$. Then
\begin{equation}\label{eq:conditional-correlation}
\begin{aligned}
 &\mathbb{E}_r\prod_{\nu=1}^s
 D_{H_\nu}^Q\bigl(n,(\kappa(\nu,i))_{i=1}^{j_\nu}\bigr)\\
 &\qquad\qquad=(\rho\log X)^{-t}
   \left\{C_{\kappa,1}(H_1,\ldots,H_s)
             +O((\log\log X)^{-1/2})\right\}.
\end{aligned}
\end{equation}
Here $C_{\kappa,1}(H_1,\ldots,H_s)$ is defined in
\eqref{eq:explicit-pattern-constant}.
If $|\mathcal M_h|\le2$ for every $h$, it is given by
\eqref{eq:derivative-rule} with $\beta=1$.
The implied constant and how large $X$ must be may depend on
the fixed functions, dimensions, support bounds,
$\kappa,A,D,c_1,c_2$, but not on $r$ or the coefficients $a_h,b_h$.
\end{lemma}

\begin{proof}
Write $\mathcal C_r$ for the average on the left-hand side of
\eqref{eq:conditional-correlation}. We first express $\mathcal C_r$
as an integral of an Euler product. We then compare that product
with zeta factors to obtain the factor $(\rho\log X)^{-t}$ and
the constant $C_{\kappa,1}(H_1,\ldots,H_s)$.

If $M=0$, all the functions are scalars and $t=0$. The result
then follows from $\mathbb E_r1=1+O(Q/X)$ and $Q=X^{o(1)}$.
Assume from now on that $M>0$.

Expanding the product of divisor sums introduces one divisor
$d_\gamma=d_{\nu,i}$ for each coordinate occurrence
$\gamma=(\nu,i)\in\mathcal G$. These divisors are separate
summation variables even when their indices refer to the same
linear form. The M\"obius factors restrict them to squarefree
integers, and the definition of $D_{H_\nu}^Q$ requires them to
be coprime to $Q$. We call the collection $(d_\gamma)_{\gamma\in\mathcal G}$
a divisor tuple. For a fixed such tuple,  put
\begin{equation*}
 q=\lcm(d_\gamma\mid\gamma\in\mathcal G).
\end{equation*}
We first need to count the integers $n$ for which each $d_\gamma$ divides
$u_{\kappa(\gamma)}(n)$.

Every prime $p\mid q$ satisfies $p>y>A$ for sufficiently large
$X$. Thus $a_h$ is invertible modulo $p$, and
\begin{equation*}
 p\mid a_hn+b_h
 \quad\Longleftrightarrow\quad
 n\equiv-b_ha_h^{-1}\,(\mathrm{mod}\,p).
\end{equation*}
Call the divisor tuple compatible if, for every $p\mid q$,
all the roots required by the occurrences with $p\mid d_\gamma$
are equal modulo $p$. If two required roots differ, there is
no such integer $n$. If they agree, there is one allowed class
modulo $p$. Since $q$ is squarefree, the Chinese remainder
theorem gives one class modulo $q$ for a compatible tuple.
Combining this with $n\equiv r\,(\mathrm{mod}\,Q)$ gives one class modulo
$Qq$, because $(q,Q)=1$. The normalized count is therefore
\begin{equation*}
 \frac{Q}{(c_2-c_1)X}
 \left(\frac{(c_2-c_1)X}{Qq}+O(1)\right)
 =\frac1q+O(Q/X).
\end{equation*}
The error is independent of the forms and of the allowed class.

Before replacing all these counts by $1/q$, we bound the total
number of divisor tuples to calculate error terms. The support of each $H_\nu$ gives
\begin{equation*}
 \prod_{i=1}^{j_\nu}d_{\nu,i}\le X^{\sigma_\nu}
 \quad \text{and} \quad
 \prod_{\gamma\in\mathcal G}d_\gamma\le X^\sigma.
\end{equation*}
For $T\ge1$, the number of ordered $M$-tuples of positive
integers with product at most $T$ is at most
\begin{equation*}
 T\sum_{d_1,\ldots,d_{M-1}\le T}\frac1{d_1\cdots d_{M-1}}
 \le T(1+\log T)^{M-1},
\end{equation*}
with the sum interpreted as $1$ when $M=1$.
The functions $H_\nu$ are fixed and bounded, so the total
counting error is
\begin{equation}\label{eq:congruence-error}
 O\left(QX^{\sigma-1}(1+\log X)^{M-1}\right).
\end{equation}
Since $\sigma<1$ and $Q=X^{o(1)}$, this is
$O_N((\log X)^{-N})$ for every fixed $N>0$.
Consequently,
\begin{equation*}
 \mathcal C_r
 =\sum_{\substack{\boldsymbol d\ \mathrm{compatible}\\
                    d_\gamma\ \mathrm{squarefree},
                    \\
                    (d_\gamma,Q)=1}}
   \frac{\prod_{\gamma\in\mathcal G}\mu(d_\gamma)}{q}
   \prod_{\nu=1}^s
    H_\nu\left(\frac{\log d_{\nu,1}}{\log X},\ldots,
               \frac{\log d_{\nu,j_\nu}}{\log X}\right)
+O_N\left((\log X)^{-N}\right).
\end{equation*}
Here $\boldsymbol d$ denotes the full list of the $M$ divisor
variables. The sum may run over all compatible tuples, since
the functions in the summand already impose the support bounds.

We next separate the divisor variables by Fourier inversion.
For $\gamma\in\mathcal G$ and a nonempty subset
$\mathcal U\subseteq\mathcal G$, put
\begin{equation*}
 z_\gamma=\frac{w_\gamma}{\log X}
          =\frac{1+iu_\gamma}{\log X},\qquad
 z_{\mathcal U}=\sum_{\gamma\in\mathcal U}z_\gamma.
\end{equation*}
Substituting $v_\gamma=\log d_\gamma/\log X$ in
\eqref{eqfourier} changes the exponential in that formula into
$d_\gamma^{-z_\gamma}$. Thus the divisor series that will occur
inside the integral is
\begin{equation*}
 \mathcal D_X(\boldsymbol z)
 =\sum_{\substack{\boldsymbol d\ \mathrm{compatible}\\
                   d_\gamma\ \mathrm{squarefree}, \ (d_\gamma,Q)=1}}
     \frac1q\prod_{\gamma\in\mathcal G}
                    \mu(d_\gamma)d_\gamma^{-z_\gamma}.
\end{equation*}
We check absolute convergence before interchanging the sum and
the integral. A prime assigned to a nonempty set
$\mathcal U$ of divisor variables contributes at most
$p^{-1-|\mathcal U|/\log X}$ in absolute value. There are at
most $2^M-1$ such sets, so the sum of the absolute values is
bounded by
\begin{equation}\label{eqabsolute}
 \prod_p\left(1+(2^M-1)p^{-1-1/\log X}\right)
 \ll_M(\log X)^{c_M}
\end{equation}
for a fixed $c_M>0$. To see the last inequality, take logarithms
and use
\begin{equation*}
 \sum_p p^{-1-1/\log X}
 \le\log\zeta(1+1/\log X)
 \le\log(1+\log X).
\end{equation*}
The bound does not depend on the Fourier variables. Together
with the rapid decay of $\Phi$, it justifies the interchange and
gives
\begin{equation*}
 \mathcal C_r
 =\int_{\mathbb R^M}\Phi(\boldsymbol u)
       \mathcal D_X(\boldsymbol z)\,\mathrm d\boldsymbol u
   +O_N((\log X)^{-N}).
\end{equation*}

We only need the part of the integral where
\begin{equation}\label{eq:central-region}
 \max_{\gamma\in\mathcal G}|u_\gamma|\le\sqrt{\log X}.
\end{equation}
Indeed, rapid decay gives
$\int_{\max|u_\gamma|>T}|\Phi(\boldsymbol u)|\,
\mathrm d\boldsymbol u\ll_B T^{-B}$ for every fixed $B>0$.
Taking $T=\sqrt{\log X}$ and using \eqref{eqabsolute} makes
the omitted integral $O_N((\log X)^{-N})$, by choosing $B$
sufficiently large. In the region \eqref{eq:central-region},
we have $\max_\gamma|z_\gamma|\ll(\log X)^{-1/2}$, which
will allow us to use the pole of $\zeta(s)$ at $s=1$.

The series $\mathcal D_X$ factors prime by prime, because both
the divisor weights and compatibility do so. For $p>y$, its
factor is
\begin{equation}\label{eq:exact-prime-factor}
 P_p(\boldsymbol z)=1+\frac1p
 \sum_{\substack{\emptyset\ne\mathcal U\subseteq\mathcal G\\
 -b_{\kappa(\gamma)}a_{\kappa(\gamma)}^{-1}\text{ equal modulo }p
       \ (\gamma\in\mathcal U)}}
       (-1)^{|\mathcal U|}p^{-z_{\mathcal U}}.
\end{equation}
The term $1$ corresponds to assigning $p$ to no divisor. For a
nonempty set $\mathcal U$, the factor $1/p$ comes from $1/q$,
the sign comes from the M\"obius functions, and
$p^{-z_{\mathcal U}}$ comes from Fourier inversion.
For $p\le y$, the factor is $1$, since these primes are excluded
from the divisors. Therefore
\begin{equation}\label{eq:fourier-correlation}
 \mathcal C_r
 =\int_{\max|u_\gamma|\le\sqrt{\log X}}
      \Phi(\boldsymbol u)\prod_{p>y}P_p(\boldsymbol z)
      \,\mathrm d\boldsymbol u
   +O_N((\log X)^{-N}).
\end{equation}

We now evaluate the product in \eqref{eq:fourier-correlation}.
With the kernels from \eqref{eq:group-kernel-beta}, write
\begin{equation*}
 K_h(\boldsymbol u)
   =K_{|\mathcal M_h|,1}
       \bigl((w_\gamma)_{\gamma\in\mathcal M_h}\bigr).
\end{equation*}
The estimate we need, uniformly in \eqref{eq:central-region}, is
\begin{equation}\label{eq:product-target}
 \prod_{p>y}P_p(\boldsymbol z)
 = (\rho\log X)^{-t}\prod_{h=1}^tK_h(\boldsymbol u)
    \left\{1+O((\log\log X)^{-1/2})\right\}.
\end{equation}
We prove it by comparing the factors of order $1/p$, then
restoring the omitted small primes and evaluating the
zeta factors.

Following the comparison in
\cite[Appendix~D]{GreenTao2010}, put
\begin{equation}\label{eq:comparison-factor}
 B_p(\boldsymbol z)
 =\prod_{h=1}^t
   \prod_{\emptyset\ne\mathcal U\subseteq\mathcal M_h}
       (1-p^{-1-z_{\mathcal U}})^{-(-1)^{|\mathcal U|}}.
\end{equation}
Each subset in this product contains only occurrences of one
linear form. This is the correct comparison at a prime where
distinct forms have distinct roots. To identify the other
primes, observe that, for $p>y$, two forms have the same root
precisely when
\begin{equation*}
 p\mid a_hb_{h'}-a_{h'}b_h.
\end{equation*}
This determinant is nonzero. Otherwise the ratios $b_h/a_h$
and $b_{h'}/a_{h'}$ would be equal; primitivity and positive
slopes would then make the two forms identical.
Put
\begin{equation*}
 \Delta=\prod_{h<h'}|a_hb_{h'}-a_{h'}b_h|,
\end{equation*}
with the empty product equal to $1$. Each determinant has
absolute value at most $2ADX$, so
$\log\Delta=O_{t,A,D}(\log X)$.

When $p\nmid\Delta$, the allowed subsets in
\eqref{eq:exact-prime-factor} are exactly the nonempty subsets
of the individual sets $\mathcal M_h$. On the other hand,
expanding \eqref{eq:comparison-factor} gives
\begin{equation*}
 B_p(\boldsymbol z)
 =1+\frac1p\sum_{h=1}^t
       \sum_{\emptyset\ne\mathcal U\subseteq\mathcal M_h}
          (-1)^{|\mathcal U|}p^{-z_{\mathcal U}}
       +O_M(p^{-2}).
\end{equation*}
Thus the terms of order $1/p$ agree. When $p\mid\Delta$,
we use the simpler bounds $P_p(\boldsymbol z)=1+O_M(p^{-1})$ and
$B_p(\boldsymbol z)=1+O_M(p^{-1})$. Since
$|p^{-z_{\mathcal U}}|\le1$ and
$|1-p^{-1-z_{\mathcal U}}|\ge1-1/p$ whenever
$\operatorname{Re} z_\gamma\ge0$, these estimates give
\begin{equation}\label{eq:ratio-factors}
 \frac{P_p(\boldsymbol z)}{B_p(\boldsymbol z)}=
 \begin{cases}
  1+O_M(p^{-2}),&p\nmid\Delta,\\
  1+O_M(p^{-1}),&p\mid\Delta,
 \end{cases}
\end{equation}
uniformly in that half plane.

The dependence on the forms is now confined to the prime
divisors of $\Delta$. There are at most
$\log\Delta/\log y$ such primes greater than $y$, and each
has reciprocal at most $1/y$. Hence
\begin{equation}\label{eq:determinant-bound}
 \sum_{\substack{p>y\\p\mid\Delta}}\frac1p
 \le\frac{\log\Delta}{y\log y}
 =O_{t,A,D}((\log\log X)^{-1/2}).
\end{equation}
Here $\log y\sim\log\log X$ and
$y=\log X/\sqrt{\log\log X}$.
Also $\sum_{p>y}p^{-2}=O(1/y)$. Applying
\begin{equation*}
\left|\prod_p(1+e_p)-1\right|\le\exp\left(\sum_p|e_p|\right)-1
\end{equation*}
to
\eqref{eq:ratio-factors} therefore gives
\begin{equation}\label{eq:product-ratios}
 \prod_{p>y}\frac{P_p(\boldsymbol z)}{B_p(\boldsymbol z)}
 =1+O_{M,A,D}((\log\log X)^{-1/2}).
\end{equation}
This proves the part of \eqref{eq:product-target} that requires
uniformity in the coefficients.

It remains to evaluate the comparison product. We split it as
\begin{equation}\label{eq:product-splitting}
 \prod_{p>y}P_p(\boldsymbol z)
 =\left(\prod_{p>y}\frac{P_p(\boldsymbol z)}{B_p(\boldsymbol z)}\right)
  \left(\prod_p B_p(\boldsymbol z)\right)
  \left(\prod_{p\le y}B_p(\boldsymbol z)^{-1}\right).
\end{equation}
The first factor has just been estimated. The last factor
will give $\rho^{-t}$, and the middle one will give
$(\log X)^{-t}\prod_{h=1}^t K_h(\boldsymbol u)$.

For each $h$, the binomial identity gives
\begin{equation*}
 \sum_{\emptyset\ne\mathcal U\subseteq\mathcal M_h}
           (-1)^{|\mathcal U|}=-1.
\end{equation*}
Consequently $B_p(\boldsymbol0)=(1-1/p)^t$. To replace
$B_p(\boldsymbol z)$ by this value for $p\le y$, use the
convergent power series for $\log(1-u)$ when $|u|<1$.
Along the segment from $\boldsymbol0$ to $\boldsymbol z$,
a derivative of a factor $\log(1-p^{-1-z_{\mathcal U}})$
has absolute value at most
\begin{equation*}
 |z_{\mathcal U}| \cdot \frac{\log p}{p-1}
 \ll_M \left( \max_\gamma  |z_\gamma| \right) \cdot \frac{\log p}{p}.
\end{equation*}
Summing over the fixed collection of subsets and then over
$p\le y$ shows that
\begin{equation*}
 \sum_{p\le y}
   |\log B_p(\boldsymbol z)-\log B_p(\boldsymbol0)|
 \ll_M (\log X)^{-1/2}(\log y)^2
\end{equation*}
in \eqref{eq:central-region}. The elementary bound
$\sum_{p\le y}(\log p)/p\ll(\log y)^2$ suffices here.
Exponentiating gives
\begin{equation}\label{eq:small-prime-factor}
 \prod_{p\le y}B_p(\boldsymbol z)^{-1}
 =\rho^{-t}
    \left\{1+O_M\bigl((\log X)^{-1/2}(\log y)^2\bigr)\right\}.
\end{equation}

For the product over all primes, the positive real parts of the
$z_\gamma$ give absolute convergence and the Euler product
identity
\begin{equation*}
 \prod_p B_p(\boldsymbol z)
 =\prod_{h=1}^t
   \prod_{\emptyset\ne\mathcal U\subseteq\mathcal M_h}
       \zeta(1+z_{\mathcal U})^{(-1)^{|\mathcal U|}}.
\end{equation*}
Uniformly as $z\to0$ with $\operatorname{Re} z>0$, the pole at $1$ gives
\begin{equation}\label{eqzetapole}
 \zeta(1+z)=z^{-1}(1+O(|z|)).
\end{equation}
In \eqref{eq:central-region}, every $z_{\mathcal U}$ is
$O_M((\log X)^{-1/2})$. Since
$z_{\mathcal U}=(\sum_{\gamma\in\mathcal U}w_\gamma)/\log X$,
the factors belonging to one set $\mathcal M_h$ give
\begin{equation*}
 \prod_{\emptyset\ne\mathcal U\subseteq\mathcal M_h}
       \zeta(1+z_{\mathcal U})^{(-1)^{|\mathcal U|}}
 =\frac{K_h(\boldsymbol u)}{\log X}
      \{1+O_M((\log X)^{-1/2})\}.
\end{equation*}
The power of $\log X$ is $-1$ by the same binomial identity.
Multiplying over the $t$ distinct indices gives
\begin{equation}\label{eq:zeta-product}
 \prod_p B_p(\boldsymbol z)
 = (\log X)^{-t}\prod_{h=1}^tK_h(\boldsymbol u)
      \{1+O_M((\log X)^{-1/2})\}.
\end{equation}
Inserting \eqref{eq:product-ratios},
\eqref{eq:small-prime-factor} and \eqref{eq:zeta-product}
into \eqref{eq:product-splitting} proves
\eqref{eq:product-target}, because
$(\log y)^2/\sqrt{\log X}=o((\log\log X)^{-1/2})$.

We now return to the integral \eqref{eq:fourier-correlation}.
By definition, the integral over all Fourier variables is
\begin{equation}\label{eq:constant-integral}
 C_{\kappa,1}(H_1,\ldots,H_s)
 =\int_{\mathbb R^M}\Phi(\boldsymbol u)
       \prod_{h=1}^tK_h(\boldsymbol u)\,\mathrm d\boldsymbol u.
\end{equation}
The kernels have at most polynomial growth, whereas $\Phi$
decays faster than every fixed power. Thus extending the
integral in \eqref{eq:fourier-correlation} to $\mathbb R^M$
after using \eqref{eq:product-target} has error $O_N((\log X)^{-N})$
for every fixed $N>0$. The error from
\eqref{eq:product-target} itself is at most a fixed multiple of
\begin{equation*}
 (\rho\log X)^{-t}(\log\log X)^{-1/2}
 \int_{\mathbb R^M}|\Phi(\boldsymbol u)|
       \prod_{h=1}^t|K_h(\boldsymbol u)|\,\mathrm d\boldsymbol u.
\end{equation*}
This integral is finite and depends only on the fixed functions
and the equality pattern. The counting error and the earlier
Fourier tail are $O_N((\log X)^{-N})$ for every fixed $N>0$.
Taking $N>t+1$ and using $\rho\le1$ absorbs them into the same
bound. We have therefore proved
\eqref{eq:conditional-correlation}, with an additive error
uniform in $r$ and in the coefficients of the forms.

It remains to identify the constant when every
$\mathcal M_h$ is a singleton or a pair. We give the calculation
so that its connection with the functions in
Section~\ref{sec:functions} is explicit; it is the calculation
of \cite[Lemma~D.2]{GreenTao2010} applied to each
$\mathcal M_h$. For a singleton the kernel is $w_\gamma$.
For a pair it is
\begin{equation}\label{eq:pair-kernel}
 \frac{w_\gamma w_{\gamma'}}{w_\gamma+w_{\gamma'}}
 =w_\gamma w_{\gamma'}\int_0^\infty
             e^{-(w_\gamma+w_{\gamma'})x_h}\,\mathrm d x_h.
\end{equation}
After inserting these identities into
\eqref{eq:constant-integral}, each coordinate occurrence
contributes one factor $w_\gamma$. The two occurrences in a
pair share the variable $x_h$, while we set $x_h=0$ for a
singleton. Differentiating \eqref{eqfourier} in every coordinate
gives, for each $\nu$ with $j_\nu>0$,
\begin{equation*}
\int_{\mathbb R^{j_\nu}}
    \Phi_\nu(u_{\nu,1},\ldots,u_{\nu,j_\nu})
    \prod_{i=1}^{j_\nu}
       \bigl(w_{\nu,i}e^{-w_{\nu,i}x_{\kappa(\nu,i)}}\bigr)
    \,\mathrm d u_{\nu,1}\cdots\mathrm d u_{\nu,j_\nu}
    =H_\nu^{[1]}
        \bigl(x_{\kappa(\nu,1)},\ldots,
              x_{\kappa(\nu,j_\nu)}\bigr).
\end{equation*}
Scalar factors remain unchanged. The rapid decay of the Fourier
weights and the factor $e^{-2x_h}$ for each pair justify
interchanging the integrals. We are left with one integral
$\mathrm d x_h$ for each pair and the product of these
$H_\nu^{[1]}$. This is exactly
\eqref{eq:derivative-rule} with $\beta=1$.
\end{proof}

\begin{corollary}\label{cor:conditional-moments}
Fix $\lambda>0$, choose $\tau=1/16$, and fix a family from Lemma~\ref{lemcancellation} and a function $G$ as in \eqref{eq:cG}.
Let $\mathcal A_X$ index exactly
\begin{equation*}
 m_X=\lceil\lambda\rho\log X\rceil
\end{equation*}
distinct primitive linear forms satisfying the coefficient and coprimality conditions of Lemma~\ref{lem:conditional}. Then, uniformly in those forms and in $r$,
\begin{equation*}
 \mathbb{E}_r Z^2=w+o(1),\qquad \mathbb{E}_r Z^4=O(1),\qquad
 \mathbb{E}_r U=c_Gv+o(1).
\end{equation*}
The pointwise inequality \eqref{eq:U-bound} also holds.
\end{corollary}

\begin{proof}
We verify the three hypotheses of
Proposition~\ref{prop:common-moments}. Take
\begin{equation*}
 R_X=\rho\log X,\qquad \xi_X(\mathcal{T})=1,\qquad
 \varepsilon_X=(\log\log X)^{-1/2},\qquad \mathbb{E}_X=\mathbb{E}_r.
\end{equation*}
Since $\rho\log X\to\infty$ by \eqref{eq:Q-estimates},
the definition of $m_X$ gives
$m_X/(\rho\log X)\to\lambda$, as required in \eqref{eq:m-R}.
Since $\xi_X=1$, the sum in \eqref{eq:abstract-average} is
\begin{equation*}
 \prod_{\ell=0}^{t-1}(m_X-\ell)
   =m_X^t\bigl(1+O_t(m_X^{-1})\bigr)
\end{equation*}
for each fixed $t$.
Every product in the expansions of $Z^2$, $U$ and $Z^4$
has at most four factors, so its total support bound is at most
$4\tau=1/4<1$.
Lemma~\ref{lem:conditional} therefore gives
\eqref{eq:abstract-correlation}, with the constant
\eqref{eq:derivative-rule} whenever each $\mathcal M_h$
is a singleton or a pair.
Proposition~\ref{prop:common-moments} now gives the three moment estimates,
and Lemma~\ref{lem:deletion} supplies the pointwise bound.
The correlation error is uniform for each fixed equality
pattern. There are only finitely many such patterns in these
moment expansions, so the resulting errors are uniform in the
whole family of forms and in the residue class.
\end{proof}

\section{The average with a fixed prime at the centre}
\label{sec:prime-average}

We average over primes $p$ at the centre with weight $\log p$,
and use \eqref{eq:U-definition} to control prime values at
neighbouring positions.

\subsection{An average with the centre fixed}

For a finite set $\mathcal H$ of distinct integers, let
$\nu_p(\mathcal H)$ be the number of residue classes occupied
by its elements modulo $p$. Define its singular series by
\begin{equation}\label{eq:singular-definition}
 \mathfrak S(\mathcal H)
 =\prod_p
  \left(1-\frac{\nu_p(\mathcal H)}p\right)
  \left(1-\frac1p\right)^{-|\mathcal H|}.
\end{equation}
For all sufficiently large primes $p$, the elements of $\mathcal H$
are distinct modulo $p$, so the corresponding factor is
$1+O_{|\mathcal H|}(p^{-2})$.
Thus the product in \eqref{eq:singular-definition} converges
and is nonnegative.

Gallagher~\cite[p.~5, (3)]{Gallagher1976} proved in 1976
that the singular series has asymptotic mean one when a fixed
number of distinct shifts vary over an interval.
The following lemma gives the form needed for our
prime-weighted moments. The central shift is fixed at zero,
while the remaining shifts vary on both sides.
Its conclusion gives \eqref{eq:abstract-average} with
$\xi_X(\mathcal T)=\mathfrak S(\{0\}\cup\mathcal T)$.

\begin{lemma}\label{lem:pinned}
For an integer $h\ge1$ put
\begin{equation*}
 \mathcal I_h=\{-h,\ldots,-1,1,\ldots,h\}.
\end{equation*}
For every fixed nonnegative integer $t$,
\begin{equation*}
 \sum_{\substack{a_1,\ldots,a_t\in\mathcal I_h\\
                  a_i\text{ distinct}}}
 \mathfrak S(\{0,a_1,\ldots,a_t\})
 =(2h)^t(1+o(1))
 \qquad(h\to\infty).
\end{equation*}
For $t=0$, both sides are one.
\end{lemma}

\begin{proof}
Assume $t\ge1$ and let $z=(\log h)/4$.
Write $P=\prod_{p\le z}p$. The prime number theorem gives
$P\le h^{1/2}$ for sufficiently large $h$.

First allow each $a_i$ to range over all integers in $[-h,h]$,
including zero and repetitions. Define the truncated product
\begin{equation*}
 S_z(\mathbf a)
 =\prod_{p\le z}
  \left(1-\frac{\nu_p(\{0,a_1,\ldots,a_t\})}{p}\right)
  \left(1-\frac1p\right)^{-(t+1)}.
\end{equation*}
The exponent remains $-(t+1)$ even when $0,a_1,\ldots,a_t$
are not distinct.

For a fixed prime $p$, choose $a_1,\ldots,a_t,x$ independently
and uniformly modulo $p$. For fixed $a_1,\ldots,a_t$, the
proportion of residues $x$ outside $\{0,a_1,\ldots,a_t\}$
is $1-\nu_p/p$. Averaging first over $a_1,\ldots,a_t$ and
then over $x$ gives
\begin{equation}\label{eq:pinned-prime-mean}
 \mathbb E\left(1-\frac{\nu_p(\{0,a_1,\ldots,a_t\})}{p}\right)
 =\Pr(x\ne0,\ x\ne a_i\text{ for every }i)
 =\left(1-\frac1p\right)^{t+1}.
\end{equation}
By \eqref{eq:pinned-prime-mean}, each normalized factor has
mean one. The Chinese remainder theorem expresses the average
of $S_z$ over all ordered tuples modulo $P$ as the product
of these means, so this average is also one.

Each residue modulo $P$ occurs $(2h+1)/P+O(1)$ times in $[-h,h]$.
Thus each residue tuple modulo $P$ has
$((2h+1)/P)^t(1+O_t(P/h))$ representatives in $[-h,h]^t$.
Since $S_z$ is nonnegative and periodic modulo $P$, its mean over
complete residue tuples gives
\begin{equation*}
 \frac1{(2h+1)^t}
 \sum_{-h\le a_1,\ldots,a_t\le h}S_z(a_1,\ldots,a_t)
 =1+O_t(P/h)=1+o(1).
\end{equation*}
By Mertens' estimate,
\begin{equation*}
 0\le S_z(\mathbf a)
 \le\prod_{p\le z}(1-1/p)^{-(t+1)}
 \ll_t(\log z)^{t+1}.
\end{equation*}
There are $O_t(h^{t-1})$ tuples with a zero coordinate or two
equal coordinates. Removing them changes the normalized mean
by $O_t(h^{-1}(\log z)^{t+1})=o(1)$.

For a remaining tuple put
\begin{equation*}
 \Delta=\prod_{i=1}^t|a_i|
         \prod_{1\le i<j\le t}|a_i-a_j|.
\end{equation*}
This is a positive integer with $\log\Delta=O_t(\log h)$.
For $p>z>2(t+1)$, all factors in the tail of
\eqref{eq:singular-definition} are positive.
If $p\nmid\Delta$, the $t+1$ elements have distinct residues
and the factor is $1+O_t(p^{-2})$. Otherwise its logarithm is
$O_t(p^{-1})$. Hence the tail product $T_z(\mathbf a)$ satisfies
\begin{equation*}
 |\log T_z(\mathbf a)|
 \ll_t\frac1z+\sum_{\substack{p>z\\p\mid\Delta}}\frac1p
 \le\frac{O_t(1)}z+\frac{O_t(\log\Delta)}{z\log z}
 =O_t\left(\frac1{\log\log h}\right).
\end{equation*}
The integer $\Delta$ has at most $\log\Delta/\log z$
distinct prime divisors greater than $z$.

Thus $T_z=1+o(1)$ uniformly over the remaining tuples.
Since $\mathfrak S=S_zT_z$ and $S_z\ge0$, replacing $S_z$
by $\mathfrak S$ in the sum over these tuples changes it
by $o(h^t)$.
The result follows from $(2h+1)^t=(2h)^t(1+o(1))$.
\end{proof}

\subsection{Correlations with one prime indicator}

In this subsection $X$ tends to infinity through positive
integers. Define
\begin{equation*}
 \vartheta(n)=(\log n)\mathbf 1_{\{n\in\mathcal P\}},
 \qquad
 \mathbb E_X^*H=\frac1X\sum_{X<n\le2X}\vartheta(n)H(n).
\end{equation*}
Set $Q=1$ in \eqref{eq:divisor-definition}, and take the expressions
to be $u_a(n)=n+a$. We omit the superscript $Q$ in this setting.

The following proposition is a special
case of OpenAI~\cite[Proposition~5.1]{OpenAI2026},
with one prime indicator ($\delta=1$) at $a_0=0$ and
$0<|a_h|\le D\log X$ for $1\le h\le t$.
We include the proof for completeness.

\begin{proposition}\label{prop:marked}
Fix nonnegative integers $j_1,\ldots,j_s$, real smoothly
extendible functions $H_\nu$ of $j_\nu$ variables, nonnegative
support bounds $\sigma_\nu$, and an equality pattern $\kappa$.
Assume that $H_\nu$ vanishes when the sum of its nonnegative
arguments exceeds $\sigma_\nu$, and that
\begin{equation*}
 \sum_{\nu=1}^s\sigma_\nu<\frac12.
\end{equation*}
Let $a_1,\ldots,a_t$ be distinct nonzero integers satisfying
$|a_h|\le D\log X$, where $D$ is fixed. Write
$\boldsymbol a_\nu=(a_{\kappa(\nu,i)})_{i=1}^{j_\nu}$. Then
\begin{equation}\label{eq:marked-correlation}
\begin{aligned}
 &\mathbb E_X^*\prod_{\nu=1}^s
      D_{H_\nu}(n,\boldsymbol a_\nu)
 =(\log X)^{-t}
 \Bigl\{\mathfrak S(\{0,a_1,\ldots,a_t\})
       C_{\kappa,1}(H_1,\ldots,H_s)\\
 &\qquad\qquad\qquad\qquad\qquad\qquad\qquad\qquad\qquad\qquad
       +O\bigl((\log X)^{-1/2}(\log\log X)^B\bigr)\Bigr\}.
\end{aligned}
\end{equation}
Here $C_{\kappa,1}(H_1,\ldots,H_s)$ is defined in
\eqref{eq:explicit-pattern-constant}.
The exponent $B$, the implied constant and how large $X$ must
be may depend on the fixed functions, dimensions, support bounds,
$\kappa$ and $D$, but not on the shifts $a_h$.
If $|\mathcal M_h|\le2$ for every $h$, the constant is given by
\eqref{eq:derivative-rule} with $\beta=1$.
\end{proposition}

\begin{proof}
Write $\sigma=\sum_\nu\sigma_\nu$, and
$M=\sum_\nu j_\nu$.
Only squarefree divisors contribute to the expansion.
For each contributing tuple, the support conditions give
\begin{equation*}
 q=\lcm(d_\gamma\mid\gamma\in\mathcal G)
 \le\prod_{\gamma\in\mathcal G}d_\gamma
 \le X^\sigma.
\end{equation*}
For a positive integer $q$, define
\begin{equation*}
 E(q)=\max_{(b,q)=1}
 \left|
   \sum_{\substack{X<n\le2X\\n\equiv b\,(\mathrm{mod}\,q)}}\vartheta(n)
   -\frac{X}{\varphi(q)}
 \right|.
\end{equation*}
Since $\sigma<1/2$, the Bombieri--Vinogradov theorem,
applied at $X$ and $2X$, gives
\begin{equation*}
 \sum_{q\le X^\sigma}E(q)
 \ll_{N,\sigma}X(\log X)^{-N}+X^{\sigma+1/2}(\log X)^2
 \ll_{N,\sigma}X(\log X)^{-N}
\end{equation*}
for every fixed $N>0$.

We next prove the same estimate with the weight
$\mu^2(q)J^{\omega(q)}$, where $J\ge1$ is fixed and
$\omega(q)$ is the number of distinct prime divisors of $q$.
We use
\begin{equation*}
 E(q)\ll\frac Xq\bigl(\log X+2^{\omega(q)}\bigr)
\end{equation*}
and for $T \ge 1$
\begin{equation*}
 \sum_{q\le X^\sigma}\frac{\mu^2(q)T^{\omega(q)}}q
 \le\prod_{p\le X^\sigma}(1+T/p)
 \ll_T (\log X)^{c_T}.
\end{equation*}
Hence, for some constant $c$ depending only on $J$,
\begin{equation*}
 \sum_{q\le X^\sigma}\mu^2(q)J^{2\omega(q)}E(q)
 \ll_J X(\log X) ^c.
\end{equation*}
By Cauchy--Schwarz and the unweighted estimate with exponent
$2N+c$,
\begin{equation*}
\begin{aligned}
 \sum_{q\le X^\sigma}\mu^2(q)J^{\omega(q)}E(q)
 &\le
 \left(\sum_{q\le X^\sigma}E(q)\right)^{1/2}
 \left(\sum_{q\le X^\sigma}
       \mu^2(q)J^{2\omega(q)}E(q)\right)^{1/2}\\
 & \ll_{N,J,\sigma}X (\log X)^{-N}.
\end{aligned}
\end{equation*}

For each $p\mid q$, the shifts $a_{\kappa(\gamma)}$ with
$p\mid d_\gamma$ must have the same residue modulo $p$.
This residue must be nonzero, since otherwise $p\mid n$,
whereas $n$ is prime and $n>X>q$.
The Chinese remainder theorem therefore gives exactly one
reduced residue class modulo $q$ for each compatible tuple.
On this class, the normalized prime sum is
$1/\varphi(q)+O(E(q)/X)$.

For each squarefree $q$, there are at most
$(2^M)^{\omega(q)}$ divisor tuples with least common multiple $q$.
The weighted estimate with $J=2^M$ and the boundedness of
the functions give a total error $O_N((\log X)^{-N})$.
If $M=0$, the assertion follows from the estimate for $q=1$.
We henceforth assume $M\ge1$.

We sum over all compatible squarefree divisor tuples,
since the functions $H_\nu$ impose the support restrictions.
Set $z_\gamma=(1+iu_\gamma)/\log X$ and use the Fourier representation
\eqref{eqfourier}, with the remaining notation as in
Section~\ref{sec:conditional}.
The resulting Euler factor at $p$ is
\begin{equation*}
 P_p^*(\mathbf z)=1+\frac1{p-1}\!
 \sum^{*}_{\emptyset\ne\mathcal U\subseteq\mathcal G}
 (-1)^{|\mathcal U|}p^{-z_{\mathcal U}},
\end{equation*}
where the star restricts the sum to those $\mathcal U$ for which all
shifts $a_{\kappa(\gamma)}$ with $\gamma\in\mathcal U$ have the same
nonzero residue modulo $p$.
Since $1/(p-1)\le2/p$, the argument for \eqref{eqabsolute}
bounds the absolute divisor series by a fixed power of $\log X$.
The rapid decay of $\Phi$ then allows us to restrict the
integration to \eqref{eq:central-region}, with error
$O_N((\log X)^{-N})$.
Put $A_p(\mathbf z)=P_p^*(\mathbf z)/B_p(\mathbf z)$ and
$\mathcal H=\{0,a_1,\ldots,a_t\}$.
For each occupied nonzero residue the sum of the signs over its
nonempty subsets is $-1$. It follows that
\begin{equation*}
 A_p(\mathbf 0)
 =\frac{1-(\nu_p(\mathcal H)-1)/(p-1)}{(1-1/p)^t}
 =\left(1-\frac{\nu_p(\mathcal H)}p\right)(1-1/p)^{-t-1}.
\end{equation*}

We compare these products without dividing by
$A_p(\mathbf 0)$, which may vanish.
 For sufficiently large $X$, we have $(\log X )^2>2D \log X$,
so the elements of $\mathcal H$ are distinct modulo every
prime $p>(\log X )^2$.
As in \eqref{eq:ratio-factors},
$A_p(\mathbf z)=1+O_M(p^{-2})$ uniformly for
$\operatorname{Re} z_\gamma\ge0$. Hence
\begin{equation*}
 \prod_{p>(\log X )^2}A_p(\mathbf z)=1+O_M((\log X )^{-2})
 \quad \text{and} \quad
 \prod_{p>(\log X )^2}A_p(\mathbf 0)=1+O_M((\log X )^{-2}).
\end{equation*}
For $p\le (\log X )^2$, the definition of $A_p(\mathbf z)$ gives
\begin{equation*}
 |A_p(\mathbf z)|\le1+\frac{c_M}{p},
 \qquad
 |A_p(\mathbf z)-A_p(\mathbf 0)|
 \ll_M \left( \max_\gamma|z_\gamma| \right) \cdot \frac{\log p}{p}.
\end{equation*}
The second bound follows by differentiating along the segment
from $\mathbf 0$ to $\mathbf z$, since every denominator
factor has modulus at least $1-1/p$.

In the region \eqref{eq:central-region},
$\max_\gamma|z_\gamma|\ll (\log X )^{-1/2}$.
Mertens' estimates give
\begin{equation*}
 \prod_{p\le (\log X )^2}(1+c_M/p)\ll_M(\log\log X)^{O_M(1)}
 \quad \text{and} \quad
 \sum_{p\le (\log X )^2}\frac{\log p}{p}\ll\log\log X.
\end{equation*}
Subtracting the finite products one factor at a time and
using the tail estimates, we obtain
\begin{equation*}
 \prod_p A_p(\mathbf z)
 =\mathfrak S(\mathcal H)
  +O_M\left((\log X)^{-1/2}(\log \log X)^{O_M(1)}\right).
\end{equation*}
The same bounds give
$\mathfrak S(\mathcal H)\ll_M(\log \log X)^{O_M(1)}$.
Combining the product estimate with \eqref{eq:zeta-product}
and integrating against $\Phi$ gives \eqref{eq:marked-correlation},
with the constant in \eqref{eq:explicit-pattern-constant}.
The error is integrable because the kernels have polynomial
growth and $\Phi$ decays rapidly.
The calculation following \eqref{eq:pair-kernel} gives
\eqref{eq:derivative-rule} for singletons and pairs.
\end{proof}

We now use these correlations to estimate the moments of $Z$ and $U$.

\begin{corollary}\label{cor:marked-moments}
Let $h=h(X)$ be a positive integer satisfying
$2h/\log X\to\lambda>0$.
Take $\tau=1/16$ and fix a family from
Lemma~\ref{lemcancellation} for this $\lambda$, together
with a function $G$ as in \eqref{eq:cG}.
Define $Z$ and $U$ on $\mathcal A_X=\mathcal I_h$,
with $u_a(n)=n+a$ and $Q=1$. Then
\begin{equation*}
 \mathbb E_X^*Z^2=w+o(1),\qquad
 \mathbb E_X^*Z^4=O(1),\qquad
 \mathbb E_X^*U=c_Gv+o(1).
\end{equation*}
\end{corollary}

\begin{proof}
Apply Proposition~\ref{prop:common-moments} with $\beta=1$ and
\begin{equation*}
 R_X=\log X,\qquad
 \xi_X(\mathcal T)=\mathfrak S(\{0\}\cup\mathcal T),\qquad
 \mathbb E_X=\mathbb E_X^*.
\end{equation*}
Since $m_X=|\mathcal I_h|=2h$, the assumption on $h$ gives
\eqref{eq:m-R}. Lemma~\ref{lem:pinned} gives
\eqref{eq:abstract-average}.

Every product in the expansions of $Z^2$, $Z^4$ and $U$
has total support bound at most $4\tau=1/4<1/2$.
Its shifts satisfy $0<|a|\le h=O(\log X)$, so
Proposition~\ref{prop:marked} gives
\eqref{eq:abstract-correlation}.
Since the functions and equality patterns range over fixed
finite sets, we may take a common exponent $B$ and put
$\varepsilon_X=(\log X)^{-1/2}(\log\log X)^B=o(1)$.
Proposition~\ref{prop:common-moments} now gives the conclusions.
\end{proof}

\section{Divisor correlations for sums of two squares}\label{sec:squares-correlations}

We now prove the estimates needed for Theorem~\ref{thm:squares}.
The argument follows Section~\ref{sec:conditional}, but the
divisor sums use the conditions $p\parallel n-a$ for primes
$p\equiv3\,(\mathrm{mod}\,4)$. There are two changes to check: the local
conditions must be counted modulo $p^2$, and the Euler product
over these primes gives a square root in place of the simple
zero of $1/\zeta(s)$. We explain these changes and then use the
same moment calculation as before.

\subsection{A necessary condition for representation}

For a prime $p\equiv3\,(\mathrm{mod}\,4)$ and an integer $m$, put
\begin{equation*}
 e_p(m)=\mathbf{1}_{\{p\parallel m\}}.
\end{equation*}
If $m=x^2+y^2$ and $p\mid m$, then $p$ divides both $x$
and $y$: otherwise $-1$ would be a quadratic residue modulo
$p$. Hence $p^2\mid m$, and
\begin{equation}\label{eq:s2-obstruction}
 m\in\mathcal{S}_2\quad\Longrightarrow\quad e_p(m)=0.
\end{equation}
For a squarefree positive integer $d$ whose prime factors
are all congruent to $3$ modulo $4$, define
\begin{equation*}
 e_d(m)=\prod_{p\mid d}e_p(m),\qquad e_1(m)=1.
\end{equation*}
Thus $e_d(m)=0$ whenever $m\in\mathcal S_2$ and $d>1$.
This will replace the condition on large prime values in
Section~\ref{sec:mechanism}: when $n-a\in\mathcal S_2$,
only $d=1$ can contribute in the coordinate for $a$.

\subsection{The Euler product and the square root normalization}

We first determine the factor that will normalize the
correlation estimate. For $\operatorname{Re} s>1$, define the absolutely
convergent product
\begin{equation*}
 E(s)=\prod_{p\equiv3\,(\mathrm{mod}\,4)}(1-p^{-s}).
\end{equation*}

\begin{lemma}\label{lem:s2-product}
There is a positive constant
\begin{equation*}
 \gamma_2=\left(\frac\pi2
                 \prod_{p\equiv3\,(\mathrm{mod}\,4)}(1-p^{-2})\right)^{1/2}
\end{equation*}
such that, uniformly as $z\to0$ with $\operatorname{Re} z>0$,
\begin{equation}\label{eq:s2-root-pole}
 E(1+z)=\gamma_2 z^{1/2}(1+O(|z|)).
\end{equation}
Here $z^{1/2}$ denotes the square root of $z$ with positive
real part.
\end{lemma}

\begin{proof}
Let $\chi_4$ be the nonprincipal character modulo $4$,
and let $L(s,\chi_4)$ be its Dirichlet $L$-function.
Comparing Euler factors gives
\begin{equation*}
 E(s)^2=\frac{L(s,\chi_4)E(2s)}{(1-2^{-s})\zeta(s)}.
\end{equation*}
Since $L(1+z,\chi_4)=\pi/4+O(|z|)$ and
$E(2+2z)=E(2)+O(|z|)$, \eqref{eqzetapole} gives
\begin{equation*}
 E(1+z)^2=\frac{\pi}{2}E(2)z(1+O(|z|))
         =\gamma_2^2z(1+O(|z|)).
\end{equation*}
The product $E(1+z)$ is positive for real $z>0$.
This fixes the sign of the square root, and analytic
continuation in a sufficiently small right half disc gives
\eqref{eq:s2-root-pole} with the stated branch.
\end{proof}

Let $y=\log X/\sqrt{\log\log X}$, as in
\eqref{eq:pre-parameters}.
Define the modulus
\begin{equation*}
 Q_2=\prod_{\substack{p\le y\\p\equiv3\,(\mathrm{mod}\,4)}}p^2.
\end{equation*}
Modulo $p^2$, there are $p-1$ residues divisible by $p$
but not by $p^2$. Thus, for each prime $p\le y$ with
$p\equiv3\,(\mathrm{mod}\,4)$, exactly $p^2-p+1$ residues satisfy
$e_p(m)=0$.
By the Chinese remainder theorem, the proportion of residues
$m\bmod Q_2$ satisfying these conditions is
\begin{equation*}
 \widetilde\rho_2
 =\prod_{\substack{p\le y\\p\equiv3\,(\mathrm{mod}\,4)}}
      \left(1-\frac1p+\frac1{p^2}\right).
\end{equation*}
This is the density used later to select residue classes.
For the Euler product calculation, we also need
\begin{equation*}
 \rho_2=\prod_{\substack{p\le y\\p\equiv3\,(\mathrm{mod}\,4)}}
             \left(1-\frac1p\right).
\end{equation*}

We record the size of these products before proceeding.
Put $v=1/\log y$. Comparing their logarithms gives
\begin{equation*}
 \bigl|\log\rho_2-\log E(1+v)\bigr|
 \ll v\sum_{p\le y}\frac{\log p}{p}
       +\sum_{p>y}p^{-1-v}+1
 \ll1.
\end{equation*}
For the last bound, partial summation and the prime number
theorem give $\sum_{p\le y}(\log p)/p\ll\log y$ and
\begin{equation*}
 \sum_{p>y}p^{-1-v}
 \ll\int_y^\infty\frac{\mathrm d t}{t^{1+v}\log t}
 =\int_1^\infty\frac{e^{-u}}u\,\mathrm d u\ll1.
\end{equation*}
The last equality uses $u=v\log t$.
Lemma~\ref{lem:s2-product} therefore gives
\begin{equation*}
 \rho_2\asymp E(1+v)\asymp(\log y)^{-1/2}.
\end{equation*}
Also,
\begin{equation*}
 1\le\frac{\widetilde\rho_2}{\rho_2}
 =\prod_{\substack{p\le y\\p\equiv3\,(\mathrm{mod}\,4)}}
       \left(1+\frac1{p(p-1)}\right)
 <e^{1/2}<2.
\end{equation*}
The upper bound follows from
$\log(1+x)\le x$ and
$\sum_{n\ge3}1/(n(n-1))=1/2$.
Also $\log Q_2\ll y=o(\log X)$, so $Q_2=X^{o(1)}$.
The correlation scale will be
\begin{equation*}
 R_2=\frac{\rho_2\sqrt{\log X}}{\gamma_2}.
\end{equation*}
Then
\begin{equation*}
 R_2\asymp\sqrt{\frac{\log X}{\log y}}\to\infty.
\end{equation*}

For each residue class $r\bmod Q_2$, define
\begin{equation}\label{eq:s2-average}
 \mathbb{E}_r^{(2)}H
 =\frac{2Q_2}{X}
   \sum_{\substack{X/2<n\le X\\n\equiv r\,(\mathrm{mod}\,Q_2)}}H(n).
\end{equation}
Then $\mathbb{E}_r^{(2)}1=1+O(Q_2/X)$, uniformly in $r$.

\subsection{Divisor sums and uniform correlations}

Let $H:[0,\infty)^j\to\mathbb R$ be smoothly extendible.
For integer shifts $\boldsymbol a=(a_1,\ldots,a_j)$, put
\begin{equation}\label{eq:s2-detector}
 D_H^{(2)}(n,\boldsymbol a)
 =\sum_{d_1,\ldots,d_j}
   \mu(d_1)\cdots\mu(d_j)
   H\left(\frac{\log d_1}{{\log X}},\ldots,\frac{\log d_j}{{\log X}}\right)
   \prod_{i=1}^j e_{d_i}(n-a_i).
\end{equation}
Each $d_i$ in \eqref{eq:s2-detector} runs over squarefree
positive integers (including $1$) whose prime factors exceed
$y$ and are congruent to $3$ modulo $4$.
The sum is finite by the compact support of $H$.
For $j=0$, the divisor sum equals the scalar $H$.

Throughout this section, we take $\beta=1/2$.
The next lemma is the counterpart of
Lemma~\ref{lem:conditional}, with $R_2$ in place of
$\rho\log X$. We use the same coordinate occurrences and
equality patterns as in Section~\ref{sec:mechanism}, and the
same constants from \eqref{eq:explicit-pattern-constant}.

\begin{lemma}\label{lem:s2-correlation}
Fix $D>0$, nonnegative integers $j_1,\ldots,j_s$,
smoothly extendible functions $H_\nu$ of $j_\nu$ variables,
nonnegative numbers $\sigma_\nu$, and an equality pattern
$\kappa$ with $t$ distinct indices.
Assume that $H_\nu$ vanishes when the sum of its nonnegative
arguments exceeds $\sigma_\nu$, and that
\begin{equation*}
 \sigma=\sum_{\nu=1}^s\sigma_\nu<\frac12.
\end{equation*}
Let $a_1,\ldots,a_t$ be distinct integers satisfying
$|a_h|\le DX$, and put
$\boldsymbol a_\nu=(a_{\kappa(\nu,i)})_{i=1}^{j_\nu}$.
Then, uniformly in these shifts and in $r\bmod Q_2$,
\begin{equation}\label{eq:s2-correlation}
 \mathbb{E}_r^{(2)}
 \prod_{\nu=1}^s D_{H_\nu}^{(2)}(n,\boldsymbol a_\nu)
 =R_2^{-t}\left\{
 C_{\kappa,1/2}(H_1,\ldots,H_s)
 +O((\log\log X)^{-1/2})\right\},
\end{equation}
where $C_{\kappa,1/2}(H_1,\ldots,H_s)$ is defined in
\eqref{eq:explicit-pattern-constant}.
The implied constant depends only on the fixed functions,
dimensions, support bounds, $\kappa$ and $D$.

If each $\mathcal M_h$ is a singleton or a pair, then
\begin{equation}\label{eq:s2-coordinate-rule}
 C_{\kappa,1/2}(H_1,\ldots,H_s)
 =\int
   \prod_{\nu=1}^s
   H_\nu^{[1/2]}
      \bigl((x_{\kappa(\nu,i)})_{i=1}^{j_\nu}\bigr)
   \prod_{\substack{1\le h\le t\\|\mathcal M_h|=2}}
      \frac{\,\mathrm{d}x_h}{\sqrt{\pi x_h}}.
\end{equation}
Here $x_h=0$ when $|\mathcal M_h|=1$, and the variables
$x_h$ with $|\mathcal M_h|=2$ are integrated over $[0,\infty)$.
\end{lemma}

\begin{proof}
We follow the proof of Lemma~\ref{lem:conditional}, keeping
track of the changes caused by the conditions $p\parallel n-a$
and by the restriction $p\equiv3\,(\mathrm{mod}\,4)$.
Write $\mathcal C_r^{(2)}$ for the left-hand side of
\eqref{eq:s2-correlation}, and put $M=\sum_{\nu=1}^s j_\nu$.
If $M=0$, all factors are scalars and the assertion follows
from $\mathbb E_r^{(2)}1=1+O(Q_2/X)$.
Assume that $M>0$.

Expand the product of divisor sums, assigning a separate
divisor $d_\gamma$ to each occurrence $\gamma\in\mathcal G$,
and put $q=\lcm(d_\gamma\mid\gamma\in\mathcal G)$.
For $p\mid q$, let
$\mathcal U=\{\gamma\in\mathcal G:p\mid d_\gamma\}$.
We need the proportion of residues modulo $p^2$ satisfying
$e_p(n-a_{\kappa(\gamma)})=1$ for every
$\gamma\in\mathcal U$.

These conditions first require the shifts to be congruent
modulo $p$. If they are not, the local density is zero.
If they are, $n$ must lie in their common class modulo $p$,
which has $p$ lifts modulo $p^2$. A lift is forbidden precisely
when it equals one of the shifts modulo $p^2$.
Let $r_p(\mathcal U)$ be the number of distinct residues
$a_{\kappa(\gamma)}\,(\mathrm{mod}\,p^2)$ for
$\gamma\in\mathcal U$. The local density is therefore
\begin{equation*}
 d_p(\mathcal U)=\frac{p-r_p(\mathcal U)}{p^2},
\end{equation*}
with $d_p(\mathcal U)=0$ when the shifts do not agree modulo
$p$. In particular, $0\le d_p(\mathcal U)\le1/p$.
If $\mathcal U\subseteq\mathcal M_h$ for one index $h$,
all its occurrences refer to the same shift, so
$d_p(\mathcal U)=1/p-1/p^2$.

By the Chinese remainder theorem, the conditions for a fixed
divisor tuple allow at most $\prod_{p\mid q}p=q$ residue
classes modulo $q^2$. Since $(q,Q_2)=1$, their normalized
count on $n\equiv r\,(\mathrm{mod}\,Q_2)$ is
\begin{equation*}
 \prod_{p\mid q}d_p(\mathcal U_p)+O(Q_2q/X),
 \qquad
 \mathcal U_p=\{\gamma:p\mid d_\gamma\}.
\end{equation*}
The support bounds give
$q\le\prod_\gamma d_\gamma\le X^\sigma$.
As in the proof of \eqref{eq:congruence-error}, the number of
divisor tuples is at most
$X^\sigma(1+\sigma\log X)^{M-1}$.
The boundedness of the fixed functions therefore gives a total
counting error
\begin{equation}\label{eq:s2-counting-error}
 O\left(Q_2X^{2\sigma-1}(1+\log X)^{M-1}\right)
 =O_N((\log X)^{-N})
\end{equation}
for every fixed $N>0$. Here we use $2\sigma<1$ and
$Q_2=X^{o(1)}$. This is where counting modulo $q^2$, rather
than modulo $q$, requires the smaller total support bound.

We next separate the divisor variables by \eqref{eqfourier}.
Use the same joint Fourier weight $\Phi$ as in
Section~\ref{sec:conditional}, and put
\begin{equation*}
 w_\gamma=1+iu_\gamma,\qquad
 z_\gamma=\frac{w_\gamma}{\log X},\qquad
 z_{\mathcal U}=\sum_{\gamma\in\mathcal U}z_\gamma.
\end{equation*}
Since $d_p(\mathcal U)\le1/p$, the absolute convergence
bound \eqref{eqabsolute} applies, now with the product
restricted to primes $p\equiv3\,(\mathrm{mod}\,4)$.
It justifies interchanging the divisor sum and the Fourier
integral. The same rapid decay argument restricts the integral
to \eqref{eq:central-region}, with error
$O_N((\log X)^{-N})$.
For $p>y$ with $p\equiv3\,(\mathrm{mod}\,4)$, the exact Euler factor is
\begin{equation}\label{eq:s2-exact-factor}
 P_p^{(2)}(\boldsymbol z)
 =1+\sum_{\emptyset\ne\mathcal U\subseteq\mathcal G}
       (-1)^{|\mathcal U|}d_p(\mathcal U)p^{-z_{\mathcal U}}.
\end{equation}
The factors at primes $p\le y$ are $1$. We have thus obtained
\begin{equation}\label{eq:s2-fourier-correlation}
 \mathcal C_r^{(2)}
 =\int_{\max|u_\gamma|\le\sqrt{\log X}}
     \Phi(\boldsymbol u)
     \prod_{\substack{p>y\\p\equiv3\,(\mathrm{mod}\,4)}}
         P_p^{(2)}(\boldsymbol z)\,\mathrm d\boldsymbol u
   +O_N((\log X)^{-N}).
\end{equation}
The remaining task is to replace the product in this integral
by $R_2^{-t}$ times the kernels with $\beta=1/2$.

For each prime $p\equiv3\,(\mathrm{mod}\,4)$, define the comparison factor
\begin{equation*}
 B_p^{(2)}(\boldsymbol z)
 =\prod_{h=1}^t
   \prod_{\emptyset\ne\mathcal U\subseteq\mathcal M_h}
       (1-p^{-1-z_{\mathcal U}})^{-(-1)^{|\mathcal U|}}.
\end{equation*}
Put $\Delta=\prod_{h<h'}|a_h-a_{h'}|$, with the empty
product equal to $1$.
If $p\nmid\Delta$, distinct shifts are distinct modulo $p$.
Only subsets of one $\mathcal M_h$ then contribute to
\eqref{eq:s2-exact-factor}. Their density is $1/p-1/p^2$,
so replacing it by $1/p$ changes the factor by $O_M(p^{-2})$.
The resulting terms of order $1/p$ are exactly those of
$B_p^{(2)}(\boldsymbol z)$.
If $p\mid\Delta$, the bound $d_p(\mathcal U)\le1/p$
suffices, as in \eqref{eq:ratio-factors}. We obtain
\begin{equation*}
 \frac{P_p^{(2)}(\boldsymbol z)}{B_p^{(2)}(\boldsymbol z)}
 =\begin{cases}
   1+O_M(p^{-2}),&p\nmid\Delta,\\
   1+O_M(p^{-1}),&p\mid\Delta,
  \end{cases}
\end{equation*}
uniformly when $\operatorname{Re} (z_\gamma) \ge0$.

The shifts satisfy $|a_h-a_{h'}|\le2DX$, and hence
$\log\Delta\ll_{t,D}\log X$.
The estimate \eqref{eq:determinant-bound} therefore applies
with this $\Delta$. Together with
$\sum_{p>y}p^{-2}=O(1/y)$, it gives
\begin{equation}\label{eq:s2-comparison-product}
 \prod_{\substack{p>y\\p\equiv3\,(\mathrm{mod}\,4)}}
   \frac{P_p^{(2)}(\boldsymbol z)}{B_p^{(2)}(\boldsymbol z)}
 =1+O_{M,D}((\log\log X)^{-1/2}).
\end{equation}
Thus the error from coincidences between different shifts is
uniform, just as for the linear forms in
Lemma~\ref{lem:conditional}.

We evaluate the comparison product by the splitting
\eqref{eq:product-splitting}, with all prime products now
restricted to $p\equiv3\,(\mathrm{mod}\,4)$.
The small primes are handled by the same logarithmic derivative
bound as in \eqref{eq:small-prime-factor}. Since
$B_p^{(2)}(\boldsymbol0)=(1-1/p)^t$, this gives
\begin{equation}\label{eq:s2-small-product}
 \prod_{\substack{p\le y\\p\equiv3\,(\mathrm{mod}\,4)}}
      B_p^{(2)}(\boldsymbol z)^{-1}
 =\rho_2^{-t}
   \{1+O_M((\log X)^{-1/2}(\log y)^2)\}
\end{equation}
in \eqref{eq:central-region}.

For the product over all primes in this progression, $E(s)$
replaces the reciprocal of $\zeta(s)$:
\begin{equation*}
 \prod_{p\equiv3\,(\mathrm{mod}\,4)}B_p^{(2)}(\boldsymbol z)
 =\prod_{h=1}^t
   \prod_{\emptyset\ne\mathcal U\subseteq\mathcal M_h}
       E(1+z_{\mathcal U})^{(-1)^{|\mathcal U|+1}}.
\end{equation*}
Lemma~\ref{lem:s2-product} gives a factor
$\gamma_2z_{\mathcal U}^{1/2}$ for each occurrence of $E$.
For each $h$, the sum of the exponents
$(-1)^{|\mathcal U|+1}$ is $1$. Thus this set of occurrences
contributes $\gamma_2(\log X)^{-1/2}$ and the kernel
$K_{|\mathcal M_h|,1/2}\bigl((w_\gamma)_{\gamma\in\mathcal M_h}\bigr)$.
Since $z_{\mathcal U}=O_M((\log X)^{-1/2})$ in the region
of integration, we obtain
\begin{equation}\label{eq:s2-large-product}
\begin{aligned}
 \prod_{p\equiv3\,(\mathrm{mod}\,4)}&B_p^{(2)}(\boldsymbol z) \\
 &=\gamma_2^t(\log X)^{-t/2}
   \prod_{h=1}^t
      K_{|\mathcal M_h|,1/2}
        \bigl((w_\gamma)_{\gamma\in\mathcal M_h}\bigr)
  \Big\{1+O_M((\log X)^{-1/2})\Big\}.
\end{aligned}
\end{equation}
Combining \eqref{eq:s2-comparison-product},
\eqref{eq:s2-small-product} and \eqref{eq:s2-large-product}
therefore gives
\begin{equation}\label{eq:s2-product-target}
 \prod_{\substack{p>y\\p\equiv3\,(\mathrm{mod}\,4)}}
     P_p^{(2)}(\boldsymbol z)
 =R_2^{-t}\prod_{h=1}^t
      K_{|\mathcal M_h|,1/2}
        \bigl((w_\gamma)_{\gamma\in\mathcal M_h}\bigr) \Big\{1+O_{M,D}((\log\log X)^{-1/2})\Big\}.
\end{equation}
Here we used
$\gamma_2^t\rho_2^{-t}(\log X)^{-t/2}=R_2^{-t}$ and
$(\log y)^2/\sqrt{\log X}=o((\log\log X)^{-1/2})$.
This explains both the normalization $R_2$ and the value
$\beta=1/2$.

We can now substitute \eqref{eq:s2-product-target} into
\eqref{eq:s2-fourier-correlation}. The integral over all
Fourier variables is
\begin{equation}\label{eq:s2-constant-integral}
 C_{\kappa,1/2}(H_1,\ldots,H_s)
 =\int_{\mathbb R^M}\Phi(\boldsymbol u)
    \prod_{h=1}^t
      K_{|\mathcal M_h|,1/2}
        \bigl((w_\gamma)_{\gamma\in\mathcal M_h}\bigr)
    \,\mathrm d\boldsymbol u,
\end{equation}
as defined in \eqref{eq:explicit-pattern-constant}.
The kernels have polynomial growth and $\Phi$ has rapid decay,
so the same integration argument as in
Lemma~\ref{lem:conditional} gives the error
$O(R_2^{-t}(\log\log X)^{-1/2})$.
The counting error \eqref{eq:s2-counting-error} and the omitted
Fourier integrals are absorbed by taking $N>t/2+1$, since
$R_2\ll\sqrt{\log X}$. This proves
\eqref{eq:s2-correlation} uniformly in the shifts and in $r$.

It remains to derive \eqref{eq:s2-coordinate-rule}.
For a singleton the kernel is $w_\gamma^{1/2}$.
For a pair, the gamma integral gives
\begin{equation*}
 \frac{w_\gamma^{1/2}w_{\gamma'}^{1/2}}
      {(w_\gamma+w_{\gamma'})^{1/2}}
 =w_\gamma^{1/2}w_{\gamma'}^{1/2}
   \int_0^\infty e^{-(w_\gamma+w_{\gamma'})x_h}
             \frac{\,\mathrm d x_h}{\sqrt{\pi x_h}}.
\end{equation*}
Insert this identity into \eqref{eq:s2-constant-integral}.
Every coordinate now contributes $w_\gamma^{1/2}$, which
changes $H_\nu$ into $H_\nu^{[1/2]}$ by
\eqref{eq:fractional-Fourier}. As in the case $\beta=1$,
a singleton has its argument set to zero, and a pair shares
one integration variable. The weight $x_h^{-1/2}$ is integrable
at zero, and the factor $e^{-2x_h}$ controls the integral at
infinity. Together with the rapid decay of $\Phi$, these facts
justify interchanging the integrals and give
\eqref{eq:s2-coordinate-rule}.
\end{proof}

\subsection{Moment estimates and the representation condition}

It remains to connect this correlation formula with the
weights from Section~\ref{sec:mechanism}. Fix $\tau=1/16$
and $\lambda>0$.
Choose $f_0,\ldots,f_k$ as in
Lemma~\ref{lem:weighted-cancellation} with $\beta=1/2$,
and put $f_{k+1}=0$.
For these functions, set
\begin{equation*}
\begin{aligned}
 w&=\sum_{j=0}^k\frac{\lambda^j}{j!}
       \norm{f_j}_{2,1/2}^2=1,\\
 v&=\lambda\sum_{j=0}^k\frac{\lambda^j}{j!}
       \norm{f_j+T_{1/2}f_{j+1}}_{2,1/2}^2.
\end{aligned}
\end{equation*}
Define $F_j=\mathrm{I}_{1/2,j} \,\, f_j$ for $0\le j\le k$,
and put $F_{k+1}=0$.

Choose a nonnegative $g_*\in C_c^\infty((0,\tau))$ with
$\int_0^\infty g_*(u)/\sqrt{\pi u}\,\mathrm{d}u=1$, and put
\begin{equation*}
 G=\mathrm{I}_{1/2,1} \,\, g_*,
 \qquad c_{G,2}=\norm{g_*}_{2,1/2}^2>0.
\end{equation*}
The normalization of $g_*$ gives $G(0)=1$, and its support
gives $G(u)=0$ for $u\ge\tau$. All these functions are
smoothly extendible and have support bound $\tau$, by
Section~\ref{subsec:fractional-cumulative}.

Let $\mathcal A\subseteq[0,X]\cap\mathbb Z$ have
$m=\lceil\lambda R_2\rceil$ elements.
Put $\widetilde F_j=F_j+F_{j+1}(\cdot,0)$ for $0\le j\le k$.
Since $F_j$ and $\widetilde F_j$ are symmetric, we may
index their divisor sums by subsets of $\mathcal A$.
Define $Z$, $Z_a$, where $a\in\mathcal A$, and $U$ by
\begin{equation*}
\begin{aligned}
 Z(n)
 &=\sum_{j=0}^k
   \sum_{\substack{\mathcal U\subseteq\mathcal A\\|\mathcal U|=j}}
   D_{F_j}^{(2)}(n,\mathcal U),\\
 Z_a(n)
 &=\sum_{j=0}^k
   \sum_{\substack{\mathcal U\subseteq\mathcal A\setminus\{a\}\\
                   |\mathcal U|=j}}
   D_{\widetilde F_j}^{(2)}(n,\mathcal U),\\
 U(n)
 &=\sum_{a\in\mathcal A}D_G^{(2)}(n,a)^2Z_a(n)^2.
\end{aligned}
\end{equation*}

\Needspace{7\baselineskip}
The following proposition gives the moment estimates and
pointwise bound needed to apply Lemma~\ref{lem:mass}.

\begin{proposition}\label{prop:s2-moments}
For every residue class $r\bmod Q_2$ and every set
$\mathcal A\subseteq[0,X]\cap\mathbb Z$ with
$|\mathcal A|=\lceil\lambda R_2\rceil$, we have,
uniformly in $r$ and $\mathcal A$,
\begin{equation}\label{eq:s2-moments}
 \mathbb{E}_r^{(2)}Z^2=w+o(1),\qquad
 \mathbb{E}_r^{(2)}Z^4=O(1),\qquad
 \mathbb{E}_r^{(2)}U=c_{G,2}v+o(1).
\end{equation}
Moreover,
\begin{equation}\label{eq:s2-event-bound}
 Z(n)^2\mathbf{1}_{\{\exists a\in \mathcal{A},\ n-a\in\mathcal{S}_2\}}
                   \le U(n)
\end{equation}
for every integer $n$.
\end{proposition}

\begin{proof}
We first prove the pointwise bound. If $n-a\in\mathcal S_2$,
then \eqref{eq:s2-obstruction} leaves only the divisor $1$
in the coordinate for $a$. Hence
$D_G^{(2)}(n,a)=G(0)=1$. For a subset
$\mathcal U\subseteq\mathcal A\setminus\{a\}$ of size $j$,
the same observation gives
\begin{equation*}
 D_{F_{j+1}}^{(2)}(n,\mathcal U\cup\{a\})
 =D_{F_{j+1}(\cdot,0)}^{(2)}(n,\mathcal U).
\end{equation*}
Combining the terms for $\mathcal U$ and
$\mathcal U\cup\{a\}$ therefore gives $Z(n)=Z_a(n)$,
as in Lemma~\ref{lem:deletion}. The summand of $U(n)$
corresponding to $a$ is then $Z(n)^2$, and all other summands
are nonnegative. This proves \eqref{eq:s2-event-bound}.

For the moment estimates, apply
Proposition~\ref{prop:common-moments} with
$D_H^{(2)}$ in place of $D_H^Q$ and
\begin{equation*}
 \beta=\frac12,\qquad R_X=R_2,\qquad
 \xi_X(\mathcal T)=1,\qquad
 \mathbb E_X=\mathbb E_r^{(2)}.
\end{equation*}
We have $m/R_2\to\lambda$, and the sum in
\eqref{eq:abstract-average} equals
$\prod_{\ell=0}^{t-1}(m-\ell)=m^t(1+o(1))$
for each fixed $t$.
Each product in the expansions of $Z^2$, $Z^4$ and $U$
has at most four factors, each with support bound $\tau$.
Thus its total support bound is at most $4\tau=1/4<1/2$.
Lemma~\ref{lem:s2-correlation}, with $D=1$, gives
\eqref{eq:abstract-correlation} with
$\varepsilon_X=(\log\log X)^{-1/2}$, uniformly in $r$
and the shifts.

By Lemma~\ref{lem:fractional-inverse} and
\eqref{eq:fractional-face},
\begin{equation*}
 F_j^{[1/2]}=f_j,\qquad
 \widetilde F_j^{[1/2]}=f_j+T_{1/2}f_{j+1},\qquad
 G^{[1/2]}=g_*.
\end{equation*}
Consequently, the constants in
Proposition~\ref{prop:common-moments} are exactly the $w$,
$v$ and $c_{G,2}$ defined above. This proves
\eqref{eq:s2-moments}, with uniform errors as claimed.
\end{proof}

The pointwise bound holds for every represented value, so
there is no small-value exceptional set in this application.
After choosing the functions so that $c_{G,2}v<w/16$,
these estimates give the hypotheses of Lemma~\ref{lem:mass}
on each residue class. In Section~\ref{sec:applications}, we
select the classes and the shifts to which this argument is
applied.

\section{Proofs of the main results}\label{sec:applications}

To prove the assertions about almost additive complements,
we use the following identity. For any
$\mathcal A\subseteq\mathbb Z_{>0}$ and
$\mathcal B\subseteq\mathbb Z_{\ge0}$,
\begin{equation}\label{eq:truncation}
 (\mathcal A+\mathcal B)\cap[1,X]
 =\bigl(\mathcal A+(\mathcal B\cap[0,X])\bigr)\cap[1,X].
\end{equation}

\subsection{Linear forms}

\begin{proof}[Proof of Theorem~\ref{thm:affine}]
Put $K_A=\max_{1\le a\le A}a/\varphi(a)$, $\lambda=2CK_A+2$ and
$\tau=1/16$. Choose $G$ as in \eqref{eq:cG} and a family from
Lemma~\ref{lemcancellation} with $c_Gv<w/16$.
In a class $r\bmod Q$ keep the forms
$\mathcal{L}_r=\{\ell_i\mid (a_i r+b_i,Q)=1\}$.
For $y>A$, primitivity and the Chinese remainder theorem give
\begin{equation*}
\begin{aligned}
 \frac1Q\sum_{r\bmod Q}|\mathcal L_r|
 &=\frac1Q\sum_{i=1}^m
   \sum_{\substack{r\bmod Q\\(a_ir+b_i,Q)=1}}1\\
 &=\rho\sum_{i=1}^m\frac{a_i}{\varphi(a_i)}
 \le CK_A\rho\log X.
\end{aligned}
\end{equation*}
Call a residue class $r\bmod Q$ good if
$|\mathcal L_r|\le2CK_A\rho\log X$.
At least half the classes are good.
On each good class, enlarge $\mathcal L_r$ to
$\lceil\lambda\rho\log X\rceil$ distinct forms by adjoining
forms $n+b$ with $0\le b<Q$ and $(r+b,Q)=1$.
There are exactly $\rho Q$ candidates. Even after discarding
those already in $\mathcal L_r$, enough remain: indeed,
$\rho Q/\log X\to\infty$ by \eqref{eq:Q-estimates}, whereas
$|\mathcal L_r|\ll_{C,A}\log X$. Since $Q<X$ for large $X$,
the added forms satisfy the coefficient bounds.

Let $\mathcal{H}$ be the set counted in \eqref{eq:main-affine}, and let
$\mathcal{V}$ be the set of integers $n\in(X/2,X]$ for which some
$\ell_i(n)$ is a prime at most $X^\tau$. For fixed $i$ and $p$, the
equation $\ell_i(n)=p$ has at most one solution. Hence
$|\mathcal{V}|\le m\pi(X^\tau)\ll_C X^\tau\log X$, and
\begin{equation*}
 \mathbb{E}_r\mathbf{1}_{\mathcal{V}}\ll_C QX^{\tau-1}\log X=o(1)
\end{equation*}
uniformly in $r$, by \eqref{eq:Q-estimates} and \eqref{eq:conditional-average}
with $c_1=1/2$ and $c_2=1$.

If $n$ in a good class lies outside $\mathcal{H}\cup\mathcal{V}$, then
some $\ell_i(n)$ is a prime greater than $X^\tau>y$. This form belongs
to $\mathcal{L}_r$, since $(\ell_i(n),Q)=1$. For the enlarged family put
$W_r=Z_r^2/w$. Lemma~\ref{lem:deletion} gives
\begin{equation*}
 W_r\mathbf{1}_{\mathcal{H}}\ge W_r-U_r/w-W_r\mathbf{1}_{\mathcal{V}}.
\end{equation*}
Corollary~\ref{cor:conditional-moments} and Lemma~\ref{lem:mass} now give
$\mathbb{E}_r\mathbf{1}_{\mathcal{H}}\ge 1/(4M_{C,A})$ on every good class, with
$M_{C,A}$ independent of the forms. Summing over the good classes yields
\begin{equation*}
 |\mathcal{H}|=\frac X{2Q}\sum_{r\bmod Q}\mathbb{E}_r\mathbf{1}_{\mathcal{H}}
              \ge \frac{X}{16M_{C,A}}.
\end{equation*}
For $0\le b_i\le X$, apply \eqref{eq:main-affine} with $2X$ in place
of $X$. On $(X,2X]$ every $\ell_i(n)$ exceeds one, so each nonprime
value is composite.
\end{proof}

\subsection{Translates of the sums of two squares}

\begin{proof}[Proof of Theorem~\ref{thm:squares}]
Take $\lambda=4\gamma_2 C+2$ and $\tau=1/16$.
Choose $G$ as in Proposition~\ref{prop:s2-moments}, and then
choose $f_0,\ldots,f_k$ from
Lemma~\ref{lem:weighted-cancellation} with $\beta=1/2$,
so that $w=1$ and $c_{G,2}v<1/16$.
For each residue class $r\bmod Q_2$, define
\begin{equation*}
 \mathcal{B}_r=\{b\in \mathcal{B}\mid e_p(r-b)=0\ \text{for all }p\le y,\ p\equiv3\,(\mathrm{mod}\,4)\}.
\end{equation*}
For $b\in\mathcal B\setminus\mathcal B_r$,
\eqref{eq:s2-obstruction} gives $n-b\notin\mathcal S_2$
whenever $n\equiv r\,(\mathrm{mod}\,Q_2)$.
By the Chinese remainder theorem,
\begin{equation*}
\begin{aligned}
 \frac1{Q_2}\sum_{r\bmod Q_2}|\mathcal B_r|
 &=\frac1{Q_2}\sum_{b\in\mathcal B}
   \sum_{r\bmod Q_2}
   \prod_{\substack{p\le y\\p\equiv3\,(\mathrm{mod}\,4)}}
       \mathbf1_{\{e_p(r-b)=0\}}\\
 &=\widetilde\rho_2|\mathcal B|
 \le2\gamma_2 C R_2.
\end{aligned}
\end{equation*}
The last inequality follows from
$|\mathcal B|\le C\sqrt{\log X}$,
$\widetilde\rho_2\le2\rho_2$ and
$R_2=\rho_2\sqrt{\log X}/\gamma_2$.
At least half the residue classes satisfy
$|\mathcal B_r|\le4\gamma_2 C R_2$.
Call these classes good.
On each good class, enlarge $\mathcal B_r$ to a set
$\mathcal A_r\subseteq[0,X]\cap\mathbb Z$ of size
$\lceil\lambda R_2\rceil$.
This is possible since $R_2=o(X)$.
Let $Z_r$ and $U_r$ be the corresponding functions in
Proposition~\ref{prop:s2-moments}.

Let $\mathcal{H}$ be the set of omissions in \eqref{eq:main-squares}.
If $n\equiv r\,(\mathrm{mod}\,Q_2)$ and $n=s+b$ with $s\in\mathcal{S}_2$ and $b\in\mathcal{B}$,
then $b\in\mathcal{B}_r$ and \eqref{eq:s2-event-bound} gives $U_r\ge Z_r^2$.
Thus \eqref{eq:mass-pointwise} holds with an empty exceptional set. By \eqref{eq:s2-moments} and
Lemma~\ref{lem:mass}, $\mathbb{E}_r^{(2)}\mathbf{1}_{\mathcal{H}}\ge1/(4M_C)$
on every good class, with $M_C$ independent of the shifts. Using
\eqref{eq:s2-average} and summing over those classes gives
$|\mathcal{H}|\ge X/(16M_C)$. The assertion for an almost complement
follows from \eqref{eq:truncation}, as in the proof of
Corollary~\ref{cor:omission}.
\end{proof}

\subsection{Gaps at a prime centre}

\begin{proof}[Proof of Theorem~\ref{thm:isolation}]
First take $X$ to be an integer. Put
$h=\lceil(C+1)\log X\rceil$ and $\lambda=2(C+1)$,
and use the shifts $\mathcal I_h$.
Choose $G$ as in \eqref{eq:cG} and $f_0,\ldots,f_k$
as in Lemma~\ref{lemcancellation}, with $\tau=1/16$
and $c_Gv<w/16$.
For $X<n\le2X$ and $a\in \mathcal{I}_h$ we have $n+a\ge X-h>X^\tau$.
Hence, with $\mathcal{H}=\{X<n\le2X\mid n+a\notin\mathcal{P}\ (\forall a\in \mathcal{I}_h)\}$,
Lemma~\ref{lem:deletion} gives $W\mathbf{1}_{\mathcal{H}}\ge W-U/w$, where
$W=Z^2/w$. Corollary~\ref{cor:marked-moments} and Lemma~\ref{lem:mass},
with the average $\mathbb E_X^*$, give
\begin{equation*}
 \frac1X\sum_{\substack{X<p\le2X\\p\in\mathcal{H}}}\log p
        =\mathbb{E}_X^*\mathbf{1}_{\mathcal{H}}\ge\frac1{4M_C}.
\end{equation*}
Since $\log p\le\log(2X)$, there are $\gg_C X/\log X$
such primes. Both neighbouring gaps exceed $h$, and
$h-C\log p\ge\log X-C\log2>0$ for sufficiently large $X$.
For real $X$, apply the integer result at $\lceil X\rceil$ and discard
at most two integers above $2X$. This gives \eqref{eq:main-isolation}
after decreasing $c$ if necessary.
\end{proof}

\section*{AI Use Disclosure}
The authors understood, organized and developed the method in \cite{OpenAI2026}. Based on this, the authors used AI to explore the possible directions that this method could take, and then compiled it into this article.
The research direction and initial mathematical framework were developed by the authors.
Generative AI was used interactively in the subsequent mathematical exploration, including
the development, testing, and refinement of parts of the construction and proof.
The authors
independently verified the final arguments and take full responsibility for the paper.

\section*{Acknowledgments}
Huixi Li is supported by the National Natural Science Foundation of China (Grant No. 12561001). 
The authors would like to thank Wren Aquila, Artyom Radomskii and so on 
for helpful comments.

\renewcommand{\bibfont}{\linespread{.95}\selectfont}
\setlength{\bibsep}{1pt plus .3pt minus .2pt}

\end{document}